\documentclass[11pt,reqno,letterpaper]{amsart}
\newif\ifmarked
\markedfalse
\usepackage[T1]{fontenc}
\usepackage{lmodern}
\usepackage{mathtools,amssymb}
\usepackage[letterpaper,textwidth=37pc,top=24mm,bottom=24mm,headsep=7mm]{geometry}
\usepackage{microtype,xcolor}
\definecolor{revisionblue}{RGB}{20,71,149}
\definecolor{linkblue}{RGB}{22,62,80}
\newcommand{\revstart}{\ifmarked\color{revisionblue}\fi}
\newcommand{\revend}{\ifmarked\color{black}\fi}
\usepackage[colorlinks=true,linkcolor=linkblue,citecolor=linkblue,urlcolor=linkblue,
 bookmarksnumbered=true]{hyperref}
\hypersetup{pdftitle={A Liouville theorem for steady Navier-Stokes flows in R3 with vorticity in a fixed plane},
 pdfauthor={Wendong Wang and Liqun Zhang},
 pdfsubject={Horizontal potentials and vorticity in a fixed plane}}
\allowdisplaybreaks[1]
\numberwithin{equation}{section}
\newtheorem{theorem}{Theorem}[section]
\newtheorem{proposition}[theorem]{Proposition}
\newtheorem{lemma}[theorem]{Lemma}
\newtheorem{corollary}[theorem]{Corollary}
\theoremstyle{definition}
\newtheorem{definition}[theorem]{Definition}
\theoremstyle{remark}
\newtheorem{remark}[theorem]{Remark}
\newtheorem*{remarknonum}{Remark}

\newcommand{\R}{\mathbb R}
\newcommand{\eps}{\varepsilon}

\newcommand{\reg}{\mathcal R}
\newcommand{\crit}{\mathcal Z}
\newcommand{\good}{\mathcal G}
\newcommand{\Max}{\mathcal M}

\newcommand{\off}{\mathcal C}
\newcommand{\wfun}{\mathsf W}
\newcommand{\afun}{\mathsf A}
\newcommand{\xfun}{\mathsf X}
\newcommand{\yfun}{\mathsf Y}
\newcommand{\cfun}{\mathsf C}
\newcommand{\ind}{\mathbf 1}
\newcommand{\dt}{\,dt}
\newcommand{\dx}{\,dx}
\newcommand{\dd}{\,d}
\newcommand{\T}{\mathcal T}
\newcommand{\trans}{\mathsf T}
\DeclareMathOperator{\diver}{div}
\DeclareMathOperator{\curl}{curl}
\DeclareMathOperator{\tr}{tr}
\DeclareMathOperator{\sgn}{sgn}
\DeclareMathOperator{\Lip}{Lip}

\DeclareMathOperator{\Res}{Res}

\newcommand{\BMO}{\mathrm{BMO}}
\newcommand{\Gtil}{\widetilde G}
\newcommand{\proofstep}[1]{%
  \par\smallskip\noindent{\normalfont\bfseries #1}\enspace\ignorespaces}
\title[A Liouville theorem for steady Navier--Stokes flows]{
A Liouville theorem for steady Navier--Stokes flows\\
in $\mathbb R^3$ with vorticity in a fixed plane}
\author{Wendong~Wang}
\address[Wendong~Wang]{School of Mathematical Sciences, Dalian University
of Technology, Dalian 116024, China}
\email{wendong@dlut.edu.cn}
\author{Liqun~Zhang}
\address[Liqun~Zhang]{Institute of Mathematics, The State Key Laboratory of
Mathematical Sciences, AMSS, and School of Mathematical Sciences, UCAS,
Beijing 100190, China}
\email{lqzhang@math.ac.cn}
\date{Revised version, December 15, 2026}
\ifmarked
\thanks{\textcolor{revisionblue}{Blue indicates new or substantially revised arguments.
The theorem statements precede the four-step proof; their detailed proofs are organized in Sections 3 and 4.}}
\fi
\begin{document}
\begin{abstract}
We prove a Liouville theorem for smooth solutions of the steady
Navier--Stokes equations in $\mathbb R^3$ with finite Dirichlet
integral and velocity tending to zero at infinity. If the vorticity
takes values in a fixed plane, then the velocity vanishes identically.
Within this class, the result extends the axisymmetric no-swirl
Liouville conclusion to flows without axial symmetry.
The proof combines the normalization of vertical primitives,
a signed comparison for horizontal potentials, and a convexity
argument in the vertical variable. A key ingredient is the
construction of a globally consistent sign across analytic critical
sets, together with the matching of pressure constants between
branches, which yields a global horizontal comparison and establishes
strict convexity of a corrected horizontal maximum, while accounting
for changes of maximizing points and exceptional heights.
The resulting convexity and decay constraints force the vorticity
to vanish.
% and complete the proof.
%We investigate the three-dimensional steady Navier--Stokes system
%when the vorticity is parallel to a fixed plane.
%\revstart
%For solutions with finite Dirichlet integral and zero velocity at infinity
%we give a proof of triviality. We normalize a vertical primitive of the
%horizontal velocity by subtracting its value at one point. Its negative Laplacian
%is the horizontal gradient of a scalar determined by the velocity
%potential. A change of sign across certain critical surfaces yields
%a comparison principle for this scalar. We use the comparison at fixed
%maximizing points to obtain a convex function of height and to exclude
%a nonzero flow.
%\revend
\end{abstract}
\maketitle

\section{Introduction}

Consider the three-dimensional stationary Navier--Stokes equations in
\(\R^3\),
\begin{equation}\label{eq:SNS}
 {\rm (SNS)}\qquad
 \begin{cases}
 -\Delta u+u\cdot\nabla u=-\nabla\pi,\\
 \diver u=0 ,
 \end{cases}
\end{equation}
with the asymptotic condition
\begin{equation}\label{eq:vanishing at infty}
 \lim_{|x|\to\infty}u(x)=0
\end{equation}
and finite Dirichlet integral
\begin{equation}\label{eq:energy bound}
 \int_{\R^3}|\nabla u|^2\dx<\infty .
\end{equation}
The Liouville problem asks whether \eqref{eq:SNS}--\eqref{eq:energy bound}
force \(u\equiv0\). For background we refer to Leray \cite{Leray},
Galdi \cite{Galdi} and Tsai \cite{Tsai-2018}. Galdi's criterion
assumes \(u\in L^{9/2}(\R^3)\). Chae \cite{Chae2014} obtained a
criterion involving \(\Delta u\in L^{6/5}(\R^3)\), whose norm has the
same scaling as the Dirichlet seminorm. Chae and Wolf \cite{ChaeWolf}
gave a logarithmic improvement of the \(L^{9/2}\) criterion.
Seregin \cite{Se} proved that the additional condition
\(u\in\BMO^{-1}(\R^3)\) suffices. See also
\cite{CPZZ,Chae2021,Chae-Wolf2019,KTW,Se2,SeWang}.
In two dimensions the scalar vorticity equation admits a maximum
principle. We refer to Gilbarg and Weinberger \cite{GW1978} for the
case of finite Dirichlet integral.

A related question in the study of possible singularities concerns
bounded ancient solutions in \(\R^3\times(-\infty,0]\), with a typical
normalization given by
\begin{equation}\label{eq:NS}
 \begin{cases}
  \partial_t u-\Delta u+u\cdot\nabla u=-\nabla p,\\
  \diver u=0,\qquad |u(0,0)|=1 .
 \end{cases}
\end{equation}
Koch, Nadirashvili, Seregin and \v Sver\'ak \cite{KNSS} studied such
Liouville questions, including the axisymmetric case without swirl.
For these axisymmetric flows the vorticity lies in a fixed plane.
We impose this geometric property directly on the stationary system.
A rotation takes the normal to the plane to \(e_3\).

\begin{theorem}\label{thm:w3=0}
Let \((u,\pi)\) be a smooth solution of \eqref{eq:SNS} satisfying
\eqref{eq:vanishing at infty} and \eqref{eq:energy bound}. Assume that
\begin{equation}\label{eq:uh-condition}
 \omega_3=\partial_1u_2-\partial_2u_1=0 .
\end{equation}
Then \(u\equiv0\) and \(\pi\) is constant.
\end{theorem}

\revstart
\begin{remarknonum}[Comparison with axisymmetric flows without swirl]
For an axisymmetric flow without swirl about the \(x_3\)-axis,
\(u=u_r(r,z)e_r+u_3(r,z)e_3\), where \(r=(x_1^2+x_2^2)^{1/2}\),
the vorticity has the form \(\omega=\omega_\theta e_\theta\).
Consequently \(\omega_3=0\). Within the class defined by
\eqref{eq:vanishing at infty} and \eqref{eq:energy bound},
Theorem~\ref{thm:w3=0} extends the axisymmetric no-swirl Liouville
conclusion of Korobkov, Pileckas and Russo \cite{KPR2015} and the
stationary consequence of Koch, Nadirashvili, Seregin and
\v Sver\'ak \cite[Theorem 5.2]{KNSS} to flows with vorticity in a
fixed plane, without an assumption of axial symmetry.
The geometric hypothesis is thus weaker in this common stationary class.
The theorem of \cite{KNSS} also treats bounded ancient solutions and
does not require a finite Dirichlet integral. Our theorem concerns the
stationary class specified above. As noted in the addendum
\cite{KPR2016}, the main Navier--Stokes result of \cite{KPR2015}
already follows from \cite[Theorem 5.2]{KNSS}, although its proof is
independent and also yields conditional Euler results.

The proof in \cite{KNSS} uses the scalar equation for
\(\omega_\theta/r\), together with a maximum principle and compactness.
Our proof also reduces the rigidity question to a scalar comparison,
but the scalar is constructed from horizontal potentials. The comparison
uses the full stationary equations, matches pressure constants across
critical sets, and yields a convex function of the vertical variable.
This provides a replacement for the scalar vorticity equation available
under axial symmetry. 
%Throughout this comparison, ``without swirl''
%means that the azimuthal velocity vanishes.
\end{remarknonum}

\subsection{Proof strategy and main ingredients}
We write \(x=(x_h,z)\), where \(x_h=(x_1,x_2)\), \(z=x_3\), and
\(u_h=(u_1,u_2)\). Horizontal differential operators carry the
subscript \(h\). For example, \((u_3)_z=\partial_z u_3\).
The rotated horizontal vorticity is
\[
 b=(-\omega_2,\omega_1)=\nabla_hu_3-(u_h)_z.
\]
The proof consists of four steps. Step~I constructs a horizontal
potential \(F\) with \(\nabla_hF=u_h\), fixes its vertical
normalization, and estimates its second derivatives. Step~II controls
the horizontal oscillation of truncated vertical integrals and chooses
the remaining affine normalization so that \(F_z\in C_0(\R^3)\).
Step~III constructs a vertical primitive \(\Gtil\), after subtracting
its value at one fixed point, and proves
\[
 \partial_z\Gtil=u_h,\qquad -\diver_h\Gtil=u_3,\qquad
 -\Delta\Gtil=b=\nabla_h(u_3-F_z).
\]
Step~IV uses a signed horizontal comparison and the strict convexity
of a corrected maximum to show that \(b=0\). The velocity is then
harmonic, and its decay gives \(u=0\).
The proof has three main features.

\smallskip
\noindent\textbf{I. Normalization and cancellation of vertical primitives.}
The condition \(\omega_3=0\) introduces a factor \(\xi_3\) in the
Fourier representation of \(u_h\). For
\(U_R(x_h)=\int_\R u_h(x_h,z)\chi(z/R)\,dz\), this gives
\[
 \|U_R\|_{\dot H_h^{3/2}}\longrightarrow0,
 \qquad
 |U_R(x_h)-U_R(y_h)|
 \le C\|U_R\|_{\dot H_h^{3/2}}|x_h-y_h|^{1/2}.
\]
These estimates control oscillations. They leave a horizontal constant
undetermined, which is retained throughout the construction of
\(\Gtil\). The normalization therefore supplies the potential identities
needed later without asserting convergence of an unnormalized vertical
integral or a global BMO bound.

\smallskip
\noindent\textbf{II. A global sign and matching pressure constants.}
The stationary equations give
\(\nabla_hQ=b_z-u_3b\) and
\(\det(\nabla_hu_3,b)=0\), with \(Q=-p-|u|^2/2\).
Analytic continuation and the local structure of the critical set
allow a consistent choice of sign \(\eps\) on \(\{b\ne0\}\).
The signed fields have normalized horizontal potentials
\(s,Y,P\) satisfying
\[
 \nabla_hs=\eps b,\qquad \nabla_hY=\eps u_3b,\qquad
 \nabla_hP=\eps\nabla_hQ,\qquad s_z=P+Y.
\]
Matching the additive pressure constants across critical sets makes
the comparison valid between arbitrary horizontal points. In
particular, the proof keeps track of the sign of each contribution
when a comparison passes from one analytic branch to another.

\smallskip
\noindent\textbf{III. Convexity with moving maxima and exceptional heights.}
The horizontal comparison bounds differences of \(Y\) by
\(\|u_3\|_\infty\) times differences of \(s\). Thus \(Y\) has a
common value \(Y_M(z)\) at the maximizers of \(s(\cdot,z)\).
Subtracting \(\int_{z_*}^zY_M(t)\,dt\) from
\(M(z)=\sup_{x_h}s(x_h,z)\) removes this transport contribution.
One-sided derivatives and symmetric differences prove convexity of
the corrected maximum, including across changes of maximizing point.
The countable exceptional set arising from analytic stratification
is handled by Corollary~\ref{lem:convex}. Strict convexity, decay,
and \(|Y_M|\le\|u_3\|_\infty M\) then exclude a positive component
of \(M\).

\smallskip
\noindent\textbf{Organization of the paper.}
Section~\ref{sec:proof} states the preliminary results and gives the
four-step proof of Theorem~\ref{thm:w3=0}.
Section~\ref{sec:geometry} proves Proposition~\ref{prop:key}, including
the critical-point classification, the global sign, and the matching
of pressure constants. Section~\ref{sec:convexity} proves
Corollary~\ref{lem:convex} and Lemma~\ref{lem:strict}.
The analytic denominator lemma is proved in Appendix~\ref{sec:appendix}.
\revend

\revstart
\section{Preliminary results and proof of Theorem~\ref{thm:w3=0}}\label{sec:proof}
\subsection{Preliminary results}
We use the whole-space decay theorem
\cite[Theorem X.5.1]{Galdi}; see also \cite[Theorem 2.1]{Chae2014}.

\begin{theorem}\label{thm:Galdi}
Under \eqref{eq:SNS}--\eqref{eq:energy bound} there is a constant
\(p_1\) such that, for every multi-index \(\gamma\),
\[
 \lim_{|x|\to\infty}
 \left(|\partial^\gamma u(x)|+
       |\partial^\gamma(\pi(x)-p_1)|\right)=0 .
\]
\end{theorem}

\begin{corollary}\label{cor:basic}
With \(p=\pi-p_1\), the following bounds hold:
\begin{equation}\label{eq:bound of u and pi}
 \begin{aligned}
 u&\in L^6\cap L^\infty,\qquad p\in L^3\cap L^\infty,
       \qquad \nabla u\in L^2\cap L^\infty,\\
 u\cdot\nabla u,\ \nabla p,\ \nabla^2u
       &\in L^{3/2}\cap L^\infty,
       \qquad |u|\,|\nabla^2u|\in L^{6/5}\cap L^\infty.
 \end{aligned}
\end{equation}
In addition,
\begin{equation}\label{eq:higher-integrability}
 \nabla u\in L^3,\qquad \nabla^2u\in L^2,
 \qquad \nabla^2p,\ \nabla^3u\in L^{3/2}\cap L^\infty.
\end{equation}
All unqualified Lebesgue spaces are over \(\R^3\).
\end{corollary}
\begin{proof}[Proof of Corollary~\ref{cor:basic}]
\proofstep{Step I. Basic bounds and multiplier normalization.}
Theorem~\ref{thm:Galdi} is the cited decay theorem. In particular,
all derivatives of \(u,p\) are bounded and vanish at infinity.
The homogeneous Sobolev inequality, with the additive constant fixed by
\(u(x)\to0\), gives
\[
 \|u\|_6\le C\|\nabla u\|_2,\qquad
 \|u\otimes u\|_3\le\|u\|_6^2,\qquad
 \|u\cdot\nabla u\|_{3/2}\le\|u\|_6\|\nabla u\|_2.
\]
Writing \(g_0=u\cdot\nabla u\), we have
\[
 \Delta p=-\partial_i\partial_j(u_i u_j)=-\diver g_0,
 \qquad \Delta u=g_0+\nabla p.
\]
The Calder\'on--Zygmund estimates give
\begin{align*}
 \|p\|_3&\le C\|u\otimes u\|_3,\\
 \|\nabla p\|_{3/2}&\le C\|g_0\|_{3/2},\\
 \|\nabla^2u\|_{3/2}
   &\le C\bigl(\|g_0\|_{3/2}+\|\nabla p\|_{3/2}\bigr),\\
 \bigl\||u|\,|\nabla^2u|\bigr\|_{6/5}
   &\le\|u\|_6\|\nabla^2u\|_{3/2}.
\end{align*}
Here and below the multiplier representatives equal the actual
derivatives. Indeed, if their difference \(H\) is harmonic, with
\(H=a-g_1\), \(a\) continuous and tending to zero at infinity,
and \(g_1\in L^r\), \(1<r<\infty\),
the mean-value identity implies
\[
 |H(x)|\le\frac1{|B_R|}\int_{B_R(x)}|a(y)|\dd y
          +|B_R|^{-1/r}\|g_1\|_r\longrightarrow0
 \qquad(R\to\infty).
\]
This also applies componentwise to the differentiated multiplier formulas.

\proofstep{Step II. Higher derivative bounds.}
Interpolation yields
\[
 \|\nabla u\|_3\le
 \|\nabla u\|_2^{2/3}\|\nabla u\|_\infty^{1/3},\qquad
 \|\nabla^2u\|_2\le
 \|\nabla^2u\|_{3/2}^{3/4}\|\nabla^2u\|_\infty^{1/4}.
\]
Consequently,
\begin{align*}
 \|\nabla g_0\|_{3/2}
 &\le C\|\nabla u\|_3^2
       +C\|u\|_6\|\nabla^2u\|_2,\\
 \|\nabla^2p\|_{3/2}
 &\le C\|\nabla g_0\|_{3/2},\\
 \|\nabla^3u\|_{3/2}
 &\le C\bigl(\|\nabla g_0\|_{3/2}
                 +\|\nabla^2p\|_{3/2}\bigr).
\end{align*}
These estimates prove \eqref{eq:higher-integrability}.
\end{proof}

We write \(x=(x_h,z)\), where \(x_h=(x_1,x_2)\) and \(z=x_3\),
\(\omega=\curl u\), and
\[
 b=(-\omega_2,\omega_1)=\nabla_h u_3-(u_h)_z,\qquad
 J(a_1,a_2)=(-a_2,a_1),\qquad b=J\omega_h.
\]
Set \(L_z^aL_h^r=L^a(\R;L^r(\R^2))\) and
\(T_h=-(-\Delta_h)^{-1}\diver_h\).
The notation \(C_0\) denotes continuous functions vanishing at infinity.

\begin{lemma}[Uniform estimates for horizontal potentials]\label{lem:horizontal-potential}
Let \(f\in C_0(\R^3;\R^2)\) and \(f^*(x_h)=\sup_z|f(x_h,z)|\).
If \(f\in L^2\) and \(f_z\in L^{3/2}\), then
\begin{equation}\label{eq:majorant-two}
 \|f^*\|_{L_h^{5/3}}^{5/3}
 \le\tfrac53\|f\|_2^{2/3}\|f_z\|_{3/2}.
\end{equation}
If \(f,f_z\in L^{3/2}\), then
\begin{equation}\label{eq:majorant-threehalf}
 \|f^*\|_{L_h^{3/2}}^{3/2}
 \le\tfrac32\|f\|_{3/2}^{1/2}\|f_z\|_{3/2}.
\end{equation}
More generally, if \(f^*\in L_h^r\), \(1<r<2\), and
\(\sigma\) is measurable with \(|\sigma|\le1\), the integral
\[
 T_h(\sigma f)(x_h,z)=\frac1{2\pi}\int_{\R^2}
       \frac{x_h-k}{|x_h-k|^2}\cdot(\sigma f)(k,z)\dd k
\]
is absolutely convergent and, for every \(L>0\), satisfies
\begin{equation}\label{eq:uniform-horizontal-kernel}
 |T_h(\sigma f)(x_h,z)|
 \le CL\sup_{|k-x_h|<L}|f(k,z)|
       +C_rL^{1-2/r}\|f^*\|_{L_h^r}.
\end{equation}
It is bounded and tends to zero as \(|(x_h,z)|\to\infty\), uniformly
over \(|\sigma|\le1\). If \(\sigma f\) is continuous, then
\(T_h(\sigma f)\in C_0(\R^3)\).
\end{lemma}

For the solution in Theorem~\ref{thm:w3=0}, define
\begin{equation}\label{eq:Fdefi}
 \bar F(x_h,z)=\int_0^{x_1}u_1(y_1,0,z)\,dy_1
       +\int_0^{x_2}u_2(x_1,y_2,z)\,dy_2
\end{equation}
and
\begin{equation}\label{eq:anchor}
 Q=-p-\tfrac12|u|^2,\qquad A=u_3-\bar F_z,\qquad X=A_z-Q.
\end{equation}

\begin{lemma}[Analytic identities]\label{lem:analytic-structure}
Under the hypotheses of Theorem~\ref{thm:w3=0}, the functions
\(u,p,\bar F,A,X\) are real analytic. With
\((D_h u_h)_{ij}=\partial_j u_i\),
\begin{align}
 \nabla_hA&=b,\qquad \nabla_hQ=b_z-u_3 b,
             \qquad Q_z=u_h\cdot b-\Delta_hA,\label{eq:lamb}\\
 \nabla_hX&=u_3 b,\qquad \det(\nabla_h u_3,b)=0,\label{eq:parallel}\\
 -\Delta b+u\cdot\nabla b&=J(D_h u_h)J^{-1}b.\label{eq:vort}
\end{align}
Moreover \(b\in L^2\), \(b_z\in L^{3/2}\), and
\(b,b_z,\nabla_hQ,Q_z\in C_0(\R^3)\).
\end{lemma}
Lemmas~\ref{lem:horizontal-potential} and~\ref{lem:analytic-structure}
are proved in Steps~II and~IV below, respectively.

\begin{proposition}[Horizontal comparison at a maximum]\label{prop:key}
Assume the hypotheses of Theorem~\ref{thm:w3=0} and \(b\not\equiv0\).
There is a sign \(\eps\), locally constant with values \(\pm1\)
on \(\reg=\{b\ne0\}\) and extended by zero elsewhere, for which
\[
 s=T_h(\eps b),\qquad Y=T_h(\eps u_3 b),\qquad
 P=T_h(\eps\nabla_h Q)
\]
are bounded and tend to zero at spatial infinity.
The functions \(s,Y\) are continuous, \(s\) is Lipschitz, and
\begin{equation}\label{eq:target}
 \nabla_hs=\eps b,\qquad \nabla_hY=\eps u_3 b,\qquad
 \nabla_hP=\eps\nabla_hQ,\qquad s_z=P+Y
\end{equation}
in distributions. The first two identities hold classically on
every plane. Near each plane with \(b(\cdot,z)\not\equiv0\), \(s\)
is \(C^1\) and \(P\) is continuous. With \(K=\|u_3\|_\infty\),
\begin{equation}\label{eq:mainLip}
 |Y(x_h,z)-Y(k,z)|\le K\,|s(x_h,z)-s(k,z)|\qquad(x_h,k\in\R^2,\ z\in\R).
\end{equation}
Outside a countable set of heights the following assertion holds.
If \(c\) is a horizontal maximum point of \(s(\cdot,t)\) and
\(b(y,t)\ne0\), \(s(y,t)<s(c,t)\), then the difference
\(P(c,z)-P(y,z)\) is analytic near \(z=t\) and
\begin{equation}\label{eq:key}
 \left.\frac{d}{dz}\big[P(c,z)-P(y,z)\big]\right|_{z=t}
 \ \ge\ |\Delta_h A(c,t)|-\eps(y,t)Q_z(y,t),\qquad
 |\Delta_h A(c,t)|>0 .
\end{equation}
Both horizontal points are held fixed in this derivative. The
conclusions hold for either overall choice of sign.
\end{proposition}
Proposition~\ref{prop:key} is proved in Section~\ref{sec:geometry},
using Appendix~\ref{sec:appendix}. We shall also use the following convexity criterion
with a countable exceptional set.

\begin{corollary}[Convexity with exceptional points]\label{lem:convex}
Let \(f\) be continuous on a compact interval, with finite one-sided
derivatives satisfying \(f'_-\le f'_+\) at every interior point.
Suppose that, except at countably many interior points,
\[
 \liminf_{r\downarrow0}
 \frac{f(t+r)+f(t-r)-2f(t)}{r^2}\ge0 .
\]
Then \(f\) is convex.
\end{corollary}

For \(b\not\equiv0\), choose the overall sign in
Proposition~\ref{prop:key} so that \(s\) is positive somewhere, and set
\begin{equation}\label{eq:maxima-definitions}
 M(z)=\sup_{x_h\in\R^2}s(x_h,z),\qquad
 \Max(z)=\{x_h:s(x_h,z)=M(z)\},\qquad K=\|u_3\|_\infty.
\end{equation}
Let \(I\) be a connected component of \(\{M>0\}\).
For \(z\in I\), the set \(\Max(z)\) is nonempty and compact, and
\eqref{eq:mainLip} gives a common value \(Y_M(z)\) of \(Y(\cdot,z)\)
on \(\Max(z)\). For a fixed \(z_*\in I\), define
\begin{equation}\label{eq:N}
 N(z)=M(z)-\int_{z_*}^zY_M(t)\dt.
\end{equation}

\begin{lemma}[Strict convexity of the corrected maximum]\label{lem:strict}
The functions \(M,N\) are locally Lipschitz on \(I\), \(Y_M\) is
continuous, and
\begin{equation}\label{eq:YM}
 |Y_M(z)|\le KM(z).
\end{equation}
The one-sided derivatives exist at every \(t\in I\) and satisfy
\begin{equation}\label{eq:one-sided}
 N'_+(t)=\max_{x_h\in\Max(t)}P(x_h,t),\qquad
 N'_-(t)=\min_{x_h\in\Max(t)}P(x_h,t).
\end{equation}
The function \(N\) is strictly convex on \(I\). More precisely, put
\[
 m(t)=\min_{c\in\Max(t)}|\Delta_hA(c,t)|.
\]
If \(J_0=[a_1,a_2]\Subset I\) and the constant \(\kappa\ge0\)
satisfies \(\kappa\le m(t)\) for every \(t\in J_0\), then
\(N(z)-\kappa z^2/2\) is convex on \(J_0\).
\end{lemma}
Corollary~\ref{lem:convex} and Lemma~\ref{lem:strict} are proved in
Section~\ref{sec:convexity}.

\subsection{Four-step proof of Theorem~\ref{thm:w3=0}}
\begin{proof}[Proof of Theorem~\ref{thm:w3=0}]
We use the normalization and bounds of Theorem~\ref{thm:Galdi}
and Corollary~\ref{cor:basic} throughout.

\proofstep{Step I. Estimates for the second derivatives of the horizontal potential.}
From \eqref{eq:Fdefi} and \(\partial_1u_2=\partial_2u_1\),
\begin{align*}
 \partial_1\bar F
 &=u_1(x_1,0,z)+\int_0^{x_2}\partial_1u_2(x_1,y_2,z)\,dy_2
   =u_1(x_h,z),\\
 \partial_2\bar F&=u_2(x_h,z),\qquad
 \Delta_h\bar F=\partial_1u_1+\partial_2u_2=-(u_3)_z.
\end{align*}
Then
\begin{equation}\label{eq:def F-bar}
\nabla_h\bar F=u_h,\qquad \bar F(0,z)=0,
\qquad \Delta_h\bar F=-\partial_3u_3.
\end{equation}
The last identity follows from $\operatorname{div}u=0$.
In particular, all second derivatives of $\bar F$ involving a horizontal
derivative are bounded, since
\[
\partial_i\partial_j\bar F=\partial_j u_i
\quad (i=1,2,\ j=1,2,3).
\]
Moreover, the two-dimensional homogeneous Sobolev embedding into BMO gives
\begin{equation}\label{eq:StepI-BMO}
\int_{\mathbb R}
 [\partial_3\bar F(\cdot,z)]_{\mathrm{BMO}(\mathbb R^2)}^2\,dz
\leq C\|\partial_3u_h\|_{L^2}^2<\infty,
\end{equation}
where $[\cdot]_{\mathrm{BMO}}$ is the BMO seminorm.

\proofstep{Normalization of the nonlinear potential.}
We next fix a normalization of the nonlinear potential that is compatible
with differentiation in $z$. Set
\[
g=(u\cdot\nabla)u_h.
\]
The horizontal momentum equations read
\begin{equation}\label{eq:f derivative}
-\Delta u_h+g+\nabla_h p=0.
\end{equation}
Taking their horizontal curl and using
$\partial_1u_2-\partial_2u_1=0$ yields
\[
\partial_1g_2-\partial_2g_1=0.
\]
The estimates in \eqref{eq:bound of u and pi} imply
\begin{equation}\label{eq:StepI-g}
g\in L^{3/2}\cap L^\infty,
\qquad \nabla g\in L^{6/5}\cap L^\infty.
\end{equation}
Indeed,
\[
|\nabla g|\leq C\bigl(|\nabla u|^2+|u|\,|\nabla^2u|\bigr),
\]
where $|\nabla u|^2\in L^1\cap L^\infty\subset L^{6/5}$
and $|u|\,|\nabla^2u|\in L^{6/5}$.
Interpolation therefore gives
\[
\partial_3g\in L^{3/2},\qquad g,\partial_3g\in L^3.
\]

The two-dimensional Hardy--Littlewood--Sobolev inequality gives
\[
\|T_h f\|_{L^6(\mathbb R^2)}
\leq C\|f\|_{L^{3/2}(\mathbb R^2)}.
\]
Define, for almost every $z$,
\[
q(\cdot,z)=T_hg(\cdot,z).
\]
Since $g$ is horizontally curl-free, $\nabla_hq=g$. Indeed,
$\nabla_h T_hg-g$ has zero divergence and zero curl and belongs
to $L^{3/2}_h$ by the Calder\'on--Zygmund inequality. It is harmonic
and therefore zero.
This specifies the unique $L_h^6$ representative of the horizontal
potential. The operator $T_h$ acts only on $x_h$ and is bounded between
the indicated spaces, so it commutes with weak differentiation in $z$ and hence
\[
\partial_3q=T_h(\partial_3g).
\]
Consequently,
\begin{equation}\label{eq:q norm}
\begin{aligned}
&\|q\|_{L_z^{3/2}L_h^6}
 +\|\partial_3q\|_{L_z^{3/2}L_h^6}
 \leq C\bigl(\|g\|_{L^{3/2}}+\|\partial_3g\|_{L^{3/2}}\bigr)<\infty,\\
&\nabla_hq=g\in L^{3/2}\cap L^\infty,
\qquad \nabla\nabla_hq=\nabla g\in L^{6/5}\cap L^\infty.
\end{aligned}
\end{equation}

\proofstep{Uniform boundedness of the nonlinear potential.}
To prove that $q$ is bounded, the one-dimensional, Banach-valued Sobolev
inequality gives
\begin{align*}
\|q\|_{L_z^\infty L_h^6}
&\leq C\|q\|_{L_z^{3/2}L_h^6}^{1/3}
          \|\partial_3q\|_{L_z^{3/2}L_h^6}^{2/3},\\
\|g\|_{L_z^\infty L_h^3}
&\leq C\|g\|_{L^3}^{2/3}\|\partial_3g\|_{L^3}^{1/3}.
\end{align*}
Combining these estimates with the two-dimensional interpolation inequality
\[
\|q(\cdot,z)\|_{L_h^\infty}
\leq C\|q(\cdot,z)\|_{L_h^6}^{1/2}
          \|\nabla_hq(\cdot,z)\|_{L_h^3}^{1/2},
\]
we obtain
\begin{equation}\label{eq:StepI-q-bounded}
\|q\|_{L^\infty}
\leq C\|q\|_{L_z^{3/2}L_h^6}^{1/6}
       \|\partial_3q\|_{L_z^{3/2}L_h^6}^{1/3}
       \|g\|_{L^3}^{1/3}\|\partial_3g\|_{L^3}^{1/6}<\infty.
\end{equation}
These estimates also provide a bounded continuous representative of $q$. In fact,
\[
q\in W^{1,3/2}(\mathbb R;L_h^6),\qquad
g\in W^{1,3}(\mathbb R;L_h^3)
\]
have continuous representatives in $z$, and the same horizontal
interpolation inequality applied to differences
gives continuity in the horizontal supremum norm.

\proofstep{The second vertical derivative.}
We can now estimate $\partial_{33}\bar F$ without assuming any bound on
an unspecified normalization function. By \eqref{eq:f derivative},
\begin{equation}\label{eq:f bar equ}
\nabla_h[-\Delta\bar F+p+q]=0.
\end{equation}
Set
\[
A_0=\partial_3u_3+p+q,\qquad c(z)=A_0(0,z).
\]
Using $\Delta_h\bar F=-\partial_3u_3$ and $\bar F(0,z)=0$ in
\eqref{eq:f bar equ}, we find
\begin{equation}\label{eq:StepI-anchored-second}
\partial_{33}\bar F(x_h,z)=A_0(x_h,z)-A_0(0,z).
\end{equation}
Thus
\begin{equation}\label{eq:StepI-anchored-bound}
\|\partial_{33}\bar F\|_{L^\infty}
\leq 2\bigl(\|\partial_3u_3\|_{L^\infty}
             +\|p\|_{L^\infty}+\|q\|_{L^\infty}\bigr)<\infty.
\end{equation}

For use in the following steps define
\[
\bar F_0(z)=-\int_0^z(z-t)c(t)\,dt,
\qquad F=\bar F-\bar F_0.
\]
Then $\bar F_0\in C^2(\mathbb R)$,
$\bar F_0''=-c\in L^\infty(\mathbb R)$, and
\begin{equation}\label{eq:nabla2F}
\partial_{33}F=A_0\in L^\infty(\mathbb R^3).
\end{equation}
In particular,
\begin{equation}\label{eq:f equ}
-\Delta F+p+q=0.
\end{equation}
To verify the mixed-norm integrability of this same normalization, observe
from \eqref{eq:StepI-anchored-second} that
\[
\nabla_h A_0=\partial_{33}u_h.
\]
For almost every $z$, the function
$A_0-T_h(\partial_{33}u_h)$ is therefore constant in $x_h$.
It belongs to
$L_h^2+L_h^3+L_h^6$, since
$\partial_3u_3(\cdot,z)\in L_h^2$,
$p(\cdot,z)\in L_h^3$, and
$q(\cdot,z),T_h(\partial_{33}u_h)(\cdot,z)\in L_h^6$.
Let \(B_R^2=\{x_h\in\R^2:|x_h|<R\}\). For \(a\in L_h^r\),
\[
 \left|\frac1{|B_R^2|}\int_{B_R^2}a(x_h)\dd x_h\right|
 \le |B_R^2|^{-1/r}\|a\|_r\longrightarrow0.
\]
Apply this to each summand in \(L_h^2+L_h^3+L_h^6\). The constant
therefore vanishes, and
\[
\partial_{33}F=A_0=T_h(\partial_{33}u_h),\qquad
\|\partial_{33}F\|_{L_z^{3/2}L_h^6}
\leq C\|\partial_{33}u_h\|_{L^{3/2}}<\infty.
\]
We have thus obtained, with one consistent choice of $F$ and $q$,
\begin{equation}\label{eq:bar F}
\partial_{33}F,\ q,\ \partial_3q\in L_z^{3/2}L_h^6,
\qquad \nabla_h^2F=\nabla_hu_h\in L^2(\mathbb R^3).
\end{equation}
Finally, all Hessian components involving a horizontal derivative are
derivatives of $u_h$, so \eqref{eq:StepI-anchored-bound} and
\eqref{eq:nabla2F} yield
\begin{equation}\label{eq:nabla2F-}
q,\ \nabla^2F,\ \nabla^2\bar F\in L^\infty(\mathbb R^3).
\end{equation}

Adding any affine function
of \(z\) to \(F\) preserves all the identities of Step~I.

\proofstep{Step II. Vertical cancellation and a bounded derivative of the potential.}
Let \(\omega=\nabla\times u\in L^2\). We use the unitary Fourier
transform with phase \(e^{-ix\cdot\xi}\). The Biot--Savart formula is
\begin{equation}\label{eq:Biot_Savart_Fourier}
 \widehat u(\xi)=\frac{i}{|\xi|^2}\,\xi\times\widehat\omega(\xi).
\end{equation}
Indeed, the multiplier gives an \(L^6\) field by fractional integration.
The difference from \(u\) is harmonic and belongs to \(L^6\).
Since \(\omega_3=0\), the horizontal components satisfy
\begin{equation}\label{eq:uh_Fourier}
 \widehat u_h(\xi_h,\xi_3)=
 \frac{i\xi_3}{|\xi_h|^2+\xi_3^2}\,\widehat b(\xi_h,\xi_3).
\end{equation}
Take a real even \(\chi\in C_c^\infty(\R)\) equal to one near zero.
Let \(\chi_R(z)=\chi(z/R)\) and
\(U_R(x_h)=\int_\R u_h(x_h,z)\chi_R(z)\,dz\).
For a mean-zero Schwartz vector field \(\phi\) on \(\R^2\),
\begin{equation}\label{eq:Plancherel_UR}
 \begin{aligned}
 \langle U_R,\phi\rangle
 &=\int_{\R^3}u_h(x_h,z)\cdot\overline{\phi(x_h)}\chi_R(z)\dx\\
 &=\int_{\R^3}\widehat u_h(\xi)
      \cdot\overline{\widehat\phi(\xi_h)}\,R\widehat\chi(R\xi_3)\dd\xi .
 \end{aligned}
\end{equation}
The second equality is a distributional Fourier pairing. Inserting
\eqref{eq:uh_Fourier} and writing \(\eta(t)=t\widehat\chi(t)\) gives
\begin{equation}\label{eq:DCT_integral}
 \langle U_R,\phi\rangle
 =\int_{\R^3}\frac{i\widehat b(\xi)\cdot
                 \overline{\widehat\phi(\xi_h)}}{|\xi_h|^2+\xi_3^2}
                    \,\eta(R\xi_3)\dd\xi .
\end{equation}
Since \(\int_\R(r^2+\tau^2)^{-2}\dd\tau=\pi/(2r^3)\) for \(r>0\),
Cauchy--Schwarz yields
\[
 |\langle U_R,\phi\rangle|\le
 C\|\eta(R\xi_3)\widehat b\|_2
 \left(\int_{\R^2}\frac{|\widehat\phi(\xi_h)|^2}{|\xi_h|^3}
                \dd\xi_h\right)^{1/2}.
\]
Since \(\int\phi=0\),
\[
 |\widehat\phi(\xi_h)|
 =\left|(2\pi)^{-1}\int_{\R^2}(e^{-ix_h\cdot\xi_h}-1)\phi(x_h)\dd x_h\right|
 \le C|\xi_h|\int_{\R^2}|x_h|\,|\phi(x_h)|\dd x_h.
\]
Thus the integral near \(\xi_h=0\) is bounded by
\(C\int_0^1 r^2r^{-3}r\dd r<\infty\), and the distant part
converges by Schwartz decay. Moreover,
\[
 |\eta(R\xi_3)\widehat b(\xi)|^2
 \le\|\eta\|_\infty^2|\widehat b(\xi)|^2,\qquad
 \eta(R\xi_3)\longrightarrow0,
\]
so dominated convergence gives
\(\|\eta(R\xi_3)\widehat b\|_2\to0\).

\smallskip
\noindent\textbf{The horizontal constant.}
The estimate controls the oscillation of \(U_R\). To see exactly
what it gives, apply Cauchy--Schwarz in \(\xi_3\) to its horizontal
Fourier transform in \eqref{eq:DCT_integral}. With
\(\|V\|_{\dot H_h^{3/2}}^2=\int|\xi_h|^3|\widehat V(\xi_h)|^2\dd\xi_h\),
\begin{equation}\label{eq:Gu}
 \|U_R\|_{\dot H_h^{3/2}}
 \le C\|\eta(R\xi_3)\widehat b\|_2=:\epsilon_R\longrightarrow0 .
\end{equation}
The homogeneous seminorm is understood modulo constants, with the
Fourier representation initially interpreted away from the origin.
For clarity, if \(|\xi_h|>0\) the integrand obeys
\[
 |\xi_h|^3|\widehat U_R(\xi_h)|^2\le
 \frac{\pi}{2}\int_{\R}|\eta(R\tau)\widehat b(\xi_h,\tau)|^2\dd\tau .
\]
This first determines \(\widehat U_R\) off the origin. For increments
we use
\[
 \int_{\R^2}\frac{|e^{ix_h\cdot\xi_h}-e^{ik\cdot\xi_h}|^2}{|\xi_h|^3}
                 \dd\xi_h=C|x_h-k|.
\]
Indeed, integrating \((e^{ix_h\cdot\xi_h}-1)\widehat U_R(\xi_h)\)
off the origin, with the Fourier inversion factor, gives a continuous
function with \(1/2\)-H\"older seminorm at most \(C\epsilon_R\).
Its difference from \(U_R\) has Fourier support at the origin and
hence is a polynomial. Since \(U_R\) is bounded for fixed \(R\)
and the constructed function has sublinear growth, the polynomial
is constant.
Integrating the resulting bound along the segment from \(0\) to
\(x_h\) in \eqref{eq:def F-bar} gives
\begin{equation}\label{eq:G}
 \begin{aligned}
 |U_R(x_h)-U_R(k)|&\le C\epsilon_R |x_h-k|^{1/2},\\
 \left|\int_\R\bar F(x_h,z)\chi_R(z)\,dz-U_R(0)\cdot x_h\right|
   &\le C\epsilon_R|x_h|^{3/2}.
 \end{aligned}
\end{equation}
No limit of \(U_R(0)\) is asserted. We retain this freedom when
taking one-sided primitives in Step~III.

\smallskip
\noindent\textbf{Proof of Lemma~\ref{lem:horizontal-potential} and normalization of \(F_z\).}
For almost every \(x_h\), the section \(f(x_h,\cdot)\) is locally
absolutely continuous. For \(\alpha>1\), decay at the lower endpoint gives
\[
 |f(x_h,z)|^\alpha
 \le\alpha\int_{-\infty}^z|f(x_h,t)|^{\alpha-1}|f_z(x_h,t)|\dt.
\]
Taking the supremum in \(z\) and then integrating in \(x_h\),
\begin{align*}
 \|f^*\|_{L_h^{5/3}}^{5/3}
 &\le\tfrac53\int_{\R^3}|f|^{2/3}|f_z|
 \le\tfrac53\left(\int|f|^2\right)^{1/3}
               \left(\int|f_z|^{3/2}\right)^{2/3},\\
 \|f^*\|_{L_h^{3/2}}^{3/2}
 &\le\tfrac32\int_{\R^3}|f|^{1/2}|f_z|
 \le\tfrac32\left(\int|f|^{3/2}\right)^{1/3}
               \left(\int|f_z|^{3/2}\right)^{2/3}.
\end{align*}
These are \eqref{eq:majorant-two}--\eqref{eq:majorant-threehalf}.
For \(r'=r/(r-1)>2\), the two pieces of the kernel obey
\begin{align*}
 \int_{|k-x_h|<L}\frac{|f(k,z)|}{|x_h-k|}\dd k
 &\le 2\pi L\sup_{|k-x_h|<L}|f(k,z)|,\\
 \int_{|k-x_h|\ge L}\frac{f^*(k)}{|x_h-k|}\dd k
 &\le\|f^*\|_{L_h^r}
       \left(2\pi\int_L^\infty\rho^{1-r'}\dd\rho\right)^{1/r'}\\
 &=\left(\frac{2\pi}{r'-2}\right)^{1/r'}
       L^{1-2/r}\|f^*\|_{L_h^r}.
\end{align*}
This proves absolute convergence and \eqref{eq:uniform-horizontal-kernel}.
The exponent \(1-2/r\) is negative. For \(\delta>0\), first take \(L\)
so that the second term is smaller than \(\delta\). For this fixed \(L\),
\[
 \sup_{|k-x_h|<L}|f(k,z)|\longrightarrow0
 \qquad\text{as } |(x_h,z)|\to\infty.
\]
Thus the decay is uniform in \(\sigma\). If \(\sigma f\) is continuous,
the integral over a disk of radius \(\eta\) about the singularity is
bounded by \(C\eta\|f\|_\infty\), and the distant part is uniformly small.
Dominated convergence on the intervening annulus proves continuity.

Apply this estimate with \(f=\partial_z u_h\), \(r=5/3\) and \(\sigma=1\).
The hypotheses follow from \eqref{eq:bound of u and pi}. We have
\(\nabla_hT_h f=f\) by the curl-free property, as in Step~I, and
\(\partial_z T_h f=T_h(\partial_{zz}u_h)=F_{zz}\).
For \(\varphi\in C_c^\infty(\R^3)\), the adjoint potential
\(T_h^*\varphi\) is \(O((1+|x_h|)^{-1})\), with compact support in
\(z\), and belongs to \(L_h^{5/2}\cap L_h^3\). Horizontal cutoffs and
the bounds \(f^*\in L_h^{5/3}\), \(f_z\in L^{3/2}\) justify
\begin{align*}
 \langle\partial_zT_hf,\varphi\rangle
 &=-\langle f,T_h^*\partial_z\varphi\rangle
   =-\langle f,\partial_z(T_h^*\varphi)\rangle\\
 &=\langle f_z,T_h^*\varphi\rangle
   =\langle T_hf_z,\varphi\rangle.
\end{align*}
The difference \(F_z-T_h f\) has zero full gradient. Subtracting a
constant multiple of \(z\) from \(F\), we conclude that
\begin{equation}\label{eq:F-bound}
 {\ F_z=T_h(\partial_z u_h)\in C_0(\R^3),\qquad
           B:=u_3-F_z\in C_0(\R^3),\qquad B_z=-p-q.\ }
\end{equation}
The last identity is precisely \eqref{eq:nabla2F}.
It is this derivative of the horizontal potential that enters the
equation for the vertical primitive.

\proofstep{Step III. The normalized vertical primitive and its identities.}
For \(a\in\R\) put \(\Gtil_a(x_h,z)=\int_a^z u_h(x_h,t)\dt\). Directly,
\[
 \partial_z\Gtil_a=u_h,\qquad \curl_h\Gtil_a=0,\qquad
 -\diver_h\Gtil_a=u_3(x_h,z)-u_3(x_h,a).
\]
Here \(\curl_h(V_1,V_2)=\partial_1 V_2-\partial_2 V_1\).
The sign in the last formula follows from incompressibility.
We will show that
\begin{equation}\label{eq:G-limit}
 \Gtil(x_h,z)=\lim_{a\to-\infty}
       \big(\Gtil_a(x_h,z)-\Gtil_a(0,0)\big)
\end{equation}
exists locally uniformly. The vector subtracted in \eqref{eq:G-limit}
is constant in all three spatial variables.

\proofstep{Construction of the normalized primitive.}
Define a candidate with value zero at the origin by
\begin{equation}\label{eq:G-Fourier}
 \Gtil(x)=(2\pi)^{-3/2}\int_{\R^3}
    \frac{e^{ix\cdot\xi}-1}{|\xi|^2}\,\widehat b(\xi)\dd\xi .
\end{equation}
For \(\ell=x-x'\ne0\), the estimate
\(|e^{i\ell\cdot\xi}-1|\le\min\{2,|\ell|\,|\xi|\}\) gives
\begin{align*}
 \int_{\R^3}\frac{|e^{i\ell\cdot\xi}-1|^2}{|\xi|^4}\dd\xi
 &\le C\left(|\ell|^2\int_0^{1/|\ell|}\dd r
             +\int_{1/|\ell|}^\infty r^{-2}\dd r\right)\\
 &\le C|\ell|.
\end{align*}
The integral in \eqref{eq:G-Fourier} is therefore absolutely
convergent by Cauchy--Schwarz. Rotation and dilation also give
\[
 \int_{\R^3}\frac{|e^{ix\cdot\xi}-e^{ix'\cdot\xi}|^2}{|\xi|^4}
                       \dd\xi=C|x-x'|.
\]
In particular,
\[
 |\Gtil(x)-\Gtil(x')|
 \le (2\pi)^{-3/2}\|b\|_2
 \left(\int_{\R^3}
       \frac{|e^{ix\cdot\xi}-e^{ix'\cdot\xi}|^2}{|\xi|^4}\dd\xi
 \right)^{1/2}
 \le C\|b\|_2|x-x'|^{1/2}.
\]
Thus \([\Gtil]_{\dot C^{0,1/2}}\le C\|b\|_2\). Differentiating in
distributions gives \(-\Delta\Gtil=b\) and, by
\eqref{eq:uh_Fourier}, \(\partial_z\Gtil=u_h\). Moreover,
\(\nabla\Gtil\in L^6\) by fractional integration and
\(\nabla^2\Gtil\in L^2\) by Plancherel. Elliptic regularity gives
smoothness. Since
\(\partial_z\curl_h\Gtil=0\) and
\(\partial_z(\diver_h\Gtil+u_3)=0\), these last two expressions are
independent of \(z\) and in \(L^6(\R^3)\). For a \(z\)-independent function \(H(x_h)\in L^6(\R^3)\),
\[
 2R\int_{\R^2}|H(x_h)|^6\dd x_h
 =\int_{-R}^R\int_{\R^2}|H(x_h)|^6\dd x_h\dd z
 \le\|H\|_{L^6(\R^3)}^6.
\]
Letting \(R\to\infty\) gives \(H=0\). Hence both expressions vanish.

\proofstep{Decay of the horizontal traces.}
For almost every \(\xi_h\ne0\) define
\[
 H_a(\xi_h)=(2\pi)^{-1/2}
   \int_{\R}\frac{e^{ia\tau}\widehat b(\xi_h,\tau)}
                  {|\xi_h|^2+\tau^2}\dd\tau .
\]
The integrand without the phase is in \(L^1_\tau\) by Cauchy--Schwarz.
Thus \(H_a(\xi_h)\to0\) as \(|a|\to\infty\) by the Riemann--Lebesgue
lemma, and
\[
 |\xi_h|^3|H_a(\xi_h)|^2\le C\int_{\R}|\widehat b(\xi_h,\tau)|^2\dd\tau .
\]
Applying dominated convergence and the increment estimate from
Step~II to \eqref{eq:G-Fourier}, we obtain
\begin{equation}\label{eq:G-trace}
 \sup_{x_h\ne k}\frac{|\Gtil(x_h,a)-\Gtil(k,a)|}{|x_h-k|^{1/2}}
 \le C\big\||\xi_h|^{3/2} H_a\big\|_2 \longrightarrow0
 \qquad (|a|\to\infty).
\end{equation}
Integrating \(\partial_z\Gtil=u_h\) now gives the exact identity
\[
 \Gtil_a(x_h,z)-\Gtil_a(0,0)-\Gtil(x_h,z)
       =\Gtil(0,a)-\Gtil(x_h,a).
\]
Thus \eqref{eq:G-trace} proves \eqref{eq:G-limit} at either end
of the vertical axis, uniformly for bounded \(x_h\) and all \(z\).
In particular,
\begin{equation}\label{eq:u3bmo}
 {\quad
 \partial_z\Gtil=u_h,\qquad -\diver_h\Gtil=u_3,\qquad
 -\Delta\Gtil=b=\nabla_h B .
 \quad}
\end{equation}
The last equality uses \(b=\nabla_h u_3-\partial_z u_h\) and
\eqref{eq:F-bound}. It identifies the source of the vector potential.

\proofstep{Step IV. Analytic identities, comparison, and vanishing of the vorticity.}
We first verify Lemma~\ref{lem:analytic-structure}.
For \(i=1,2\), symmetry of \(D_h u_h\) gives
\[
 \partial_i\tfrac12|u_h|^2
 =\sum_{j=1}^2u_j\partial_i u_j
 =\sum_{j=1}^2u_j\partial_j u_i.
\]
Set \(X_0=\tfrac12|u|^2-q\). Then
\begin{equation}\label{eq:B-start}
 \begin{aligned}
 B_z&=(u_3)_z-F_{zz}=-p-q=Q+X_0,\\
 \nabla_hX_0
 &= (u_h\cdot\nabla_h)u_h+u_3\nabla_h u_3
      -(u_h\cdot\nabla_h)u_h-u_3(u_h)_z
   =u_3(\nabla_h u_3-(u_h)_z)=u_3 b,\\
 \Delta_hB&=\Delta_h u_3-\partial_z\Delta_hF
            =\Delta_h u_3+(u_3)_{zz}=\Delta u_3.
 \end{aligned}
\end{equation}
By \eqref{eq:StepI-anchored-second} and \eqref{eq:anchor},
\[
 A_z=(u_3)_z-\bar F_{zz}=-p-q+c(z)=Q+X_0+c(z),
 \qquad X=X_0+c(z),\qquad \nabla_hA=b.
\]
Also,
\[
 \Delta_hA=\Delta_h u_3-\partial_z\Delta_h\bar F
           =\Delta_h u_3+(u_3)_{zz}=\Delta u_3.
\]
Consequently,
\begin{align*}
 \nabla_hQ
 &=\nabla_hB_z-\nabla_hX_0=b_z-u_3 b,\\
 Q_z
 &=-p_z-u_h\cdot (u_h)_z-u_3(u_3)_z\\
 &=-\Delta u_3+u_h\cdot\nabla_h u_3+u_3(u_3)_z-u_h\cdot (u_h)_z-u_3(u_3)_z\\
 &=u_h\cdot b-\Delta_hA,\\
 0=\curl_h\nabla_hX
 &=\partial_1(u_3 b_2)-\partial_2(u_3 b_1)\\
 &=(\partial_1u_3)b_2-(\partial_2u_3)b_1
      +u_3(\partial_1b_2-\partial_2b_1)
   =\det(\nabla_h u_3,b).
\end{align*}
These are \eqref{eq:lamb}--\eqref{eq:parallel}.
The horizontal part of the vorticity equation is
\[
 -\Delta\omega_h+u\cdot\nabla\omega_h=(D_h u_h)\omega_h.
\]
Multiplication by \(J\), with \(\omega_h=J^{-1}b\), proves
\eqref{eq:vort}.

The system
\[
 -\Delta u=\curl\omega,\qquad
 -\Delta\omega+u\cdot\nabla\omega=\omega\cdot\nabla u
\]
has diagonal elliptic principal part and polynomial lower-order terms.
Interior analytic regularity \cite{Morrey} gives analyticity of
\(u,\omega\). Since
\(\nabla p=\Delta u-u\cdot\nabla u\), the pressure is analytic as well.
For \(\bar F\), local complexification of the integrands in
\eqref{eq:Fdefi}, on a neighborhood of each compact integration
segment, gives analyticity in all three variables.
Thus \(A,X\) are analytic. Finally,
\[
 |b|\le C|\nabla u|,\qquad |b_z|\le C|\nabla^2u|,
 \qquad |\nabla_hQ|+|Q_z|
       \le C\bigl(|\nabla p|+|u|\,|\nabla u|\bigr),
\]
and Corollary~\ref{cor:basic} and Theorem~\ref{thm:Galdi} give
all remaining assertions of Lemma~\ref{lem:analytic-structure}.

\proofstep{The convexity contradiction.}
Assume now that \(b\not\equiv0\). Apply Proposition~\ref{prop:key}
to obtain \(s,Y,P\), choose the overall sign so that \(s>0\)
somewhere, and use \(M,\Max,I,N\) from
\eqref{eq:maxima-definitions}--\eqref{eq:N}.
The local model
\[
 A=r^2,\quad u_3=r^3,\quad X-X(0)=\tfrac25r^5,
 \qquad s=r|r|,\quad Y-Y(0)=\tfrac25|s|^{5/2}
\]
illustrates the signed change used in Proposition~\ref{prop:key}.
The pressure comparison includes the derivatives of the branch constants;
their contribution is the nonnegative sum in \eqref{eq:exact-key}.

By Lemma~\ref{lem:strict}, \(N\) is strictly convex on
\(I=(a,b_0)\). Hence \(D=N'_+\) is strictly increasing: equality
\(D(t_1)=D(t_2)\), \(t_1<t_2\), would force \(N\) to be affine
on \([t_1,t_2]\). Moreover,
\begin{equation}\label{eq:final-ode}
 M'=D+Y_M\quad\text{a.e. on }I,\qquad
 |Y_M|\le KM,\qquad |D(z)|\le\sup_{x_h}|P(x_h,z)|.
\end{equation}
The global Lipschitz continuity of \(s\) implies
\[
 |M(z_1)-M(z_2)|\le
 \sup_{x_h}|s(x_h,z_1)-s(x_h,z_2)|\le\Lip(s)|z_1-z_2|.
\]
Thus \(M=0\) at each finite endpoint of \(I\). At an infinite
endpoint, \(D\to0\) by the uniform spatial decay of \(P\).
Fix \(t\in I\).

If \(D(t)\ge0\), then \(D(z)>0\) for \(z>t\).
For any \(t_1\in(t,b_0)\),
\(D(z)\ge D(t_1)>0\) on \([t_1,b_0)\); therefore \(b_0\ne+\infty\).
For \(t<r<b_0<\infty\), \eqref{eq:final-ode} gives
\begin{align*}
 (e^{Kz}M)'&=e^{Kz}(D+Y_M+KM)\ge e^{Kz}D,\\
 e^{Kr}M(r)-e^{Kt}M(t)
 &\ge\int_t^r e^{Kz}D(z)\dd z\ge0.
\end{align*}
Letting \(r\uparrow b_0\) yields
\(-e^{Kt}M(t)\ge0\), a contradiction.

If \(D(t)<0\), then \(D(z)\le D(t)<0\) for \(z<t\),
which excludes \(a=-\infty\). For \(a<r<t\),
\begin{align*}
 (e^{-Kz}M)'&=e^{-Kz}(D+Y_M-KM)\le e^{-Kz}D,\\
 e^{-Kt}M(t)-e^{-Kr}M(r)
 &\le\int_r^t e^{-Kz}D(z)\dd z.
\end{align*}
As \(r\downarrow a> -\infty\), the left-hand side tends to
\(e^{-Kt}M(t)>0\), whereas the right-hand side is at most
\(D(t)\int_a^t e^{-Kz}\dd z<0\). This is again a contradiction.

We conclude that \(b=0\). Since \(b=(-\omega_2,\omega_1)\)
and \(\omega_3=0\),
\[
 \curl u=0,\qquad \diver u=0,\qquad
 -\Delta u=\curl\curl u-\nabla\diver u=0.
\]
Each component is entire harmonic and belongs to \(L^6\), so
\[
 |u_i(x)|\le\frac1{|B_R|}\int_{B_R(x)}|u_i(y)|\dd y
 \le C R^{-1/2}\|u_i\|_6\longrightarrow0.
\]
Thus \(u=0\), and \eqref{eq:SNS} gives \(\nabla\pi=0\).
\end{proof}

%\subsection{Remarks on the vertical primitive}
%\begin{remark}[Why a constant is subtracted]\label{rem:model}
%The following two fields illustrate the precise limitation of vertical
%integration under the kinematic hypotheses alone. Fix \(0<\beta<1/2\),
%let \(R_x=(1+|x|^2)^{1/2}\), and set
%\[
% \psi=x_1 R_x^\beta,\quad\text{or}\quad
% \psi=x_1zR_x^{\beta-1},\qquad
% u_h=\partial_z\nabla_h\psi,\quad u_3=-\Delta_h\psi .
%\]
%Both fields are solenoidal, have \(\omega_3=0\), and satisfy
%\(|u|\le CR_x^{\beta-1}\), \(|\nabla u|\le CR_x^{\beta-2}\).
%In particular,
%\[
% \int_{\R^3}|\nabla u|^2\dx
% \le C\int_0^\infty (1+r^2)^{\beta-2}r^2\dd r<\infty,
% \qquad \beta<\tfrac12,
%\]
%and \(u(x)\to0\) as \(|x|\to\infty\). In the first
%case \(u_h\) is odd in \(z\), so \(U_R=0\) for every even cutoff.
%Yet \(\int_a^0 u_1(0,z)\,dz=1-(1+a^2)^{\beta/2}\), and
%\(\bar F=\partial_z\psi\) grows like \(r^\beta\) on
%\((x_1,x_2,z)=(r,0,r)\). In the second case
%\(u_1(0,z)=(1+\beta z^2)(1+z^2)^{(\beta-3)/2}\), so
%\(U_{R,1}(0)\) grows like \(R^\beta\) for nonnegative cutoffs.
%These examples concern the inference from \eqref{eq:DCT_integral}
%alone. No claim is made that they solve \eqref{eq:SNS}.
%\end{remark}

\begin{remark}[The role of the BMO criterion]
The skew matrix
\[
 D=\begin{pmatrix}
  0&0&\Gtil_1\\ 0&0&\Gtil_2\\ -\Gtil_1&-\Gtil_2&0
 \end{pmatrix}
 \quad\text{satisfies}\quad
 u_i=\sum_{j=1}^3\partial_j D_{ij}.
\]
Consequently \(\Gtil\in\BMO(\R^3)\) would suffice by
\cite[Theorem 1.1]{Se}. The oscillation bound obtained from
\eqref{eq:G-Fourier} on balls of radius \(R\) is \(O(R^{1/2})\).
We use the equation for \(-\Delta\Gtil\) in \eqref{eq:u3bmo} to
show that its source vanishes.
\end{remark}

\revend

\section{Proof of Proposition~\ref{prop:key}}\label{sec:geometry}

Throughout this section \(b\not\equiv0\). We use the analytic pair
\(A,X\) in \eqref{eq:anchor}, the identities
\eqref{eq:lamb}--\eqref{eq:vort}, and the bounds of
Corollary~\ref{cor:basic} and Lemma~\ref{lem:horizontal-potential}.
All comparisons of the values of \(A,X\) are on one horizontal plane.

First let \(c\) be a \(C^1\) curve of horizontal critical points,
so that \(b(c(z),z)=0\), and set \(H=D_h^2A(c(z),z)\). Differentiation
along this curve and \eqref{eq:lamb} give
\[
 \begin{aligned}
 0&=\frac{d}{dz}b(c(z),z)=Hc'(z)+b_z(c(z),z),\\
 Q_z(c(z),z)&=-\tr H,\qquad \nabla_hQ(c(z),z)=b_z(c(z),z).
 \end{aligned}
\]
Hence the total derivative of the pressure trace is
\begin{equation}\label{eq:critical}
 \begin{aligned}
 \frac{d}{dz}Q(c(z),z)
 &=Q_z(c(z),z)+\nabla_hQ(c(z),z)\cdot c'(z)\\
 &=-\tr H-c'(z)^{\trans}Hc'(z).
 \end{aligned}
\end{equation}

\subsection{A local description of the critical set}
Let \(\reg=\{b\ne0\}\) and \(\crit=\{b=0\}\).
We call a slice at height \(z\) nonconstant if
\(b(\cdot,z)\not\equiv0\). Points of \(\reg\) will be called regular.

\begin{lemma}[Sections of a planar zero set]\label{lem:zero}
Let \(D(t,z)\) be real analytic on an open rectangle. Outside a
countable set of heights \(z_0\), every zero \((t_0,z_0)\) lies on
a local analytic graph \(t=t(z)\) of zeros, with \(t(z_0)=t_0\).
\end{lemma}
\begin{proof}
If \(D\equiv0\) take the constant graph. Otherwise choose \(t_*\)
so that \(D(t_*,\cdot)\) is nontrivial. Heights at which
\(D(\cdot,z)\equiv0\) belong to its discrete zero set. At any other
zero the order \(k\) in \(t\) is finite and positive.
For each fixed \(k\), cover the zeros of order \(k\) by a countable
family of implicit function boxes for
\(\partial_t^{k-1}D=0\), since \(\partial_t^kD\ne0\) there.
In such a box all order-\(k\) zeros lie on the same graph \(t=\phi(z)\).
The analytic function \(D(\phi(z),z)\) either vanishes identically or
has discrete zeros. In the latter case discard those heights.
Take the union over the boxes and \(k\). Countability follows from
second countability of the plane and discreteness of the zero sets
in the height intervals.
\end{proof}

\begin{lemma}[Horizontal critical points]\label{lem:critical-set}
Outside a countable set of heights, the slice is nonconstant and
every critical point \(x_h^{0}\) of \(A(\cdot,z_0)\) has one of the
following two descriptions.
\begin{enumerate}
\item[\rm (i)] The point is isolated on the slice. In some
three-dimensional neighborhood of \((x_h^{0},z_0)\) the regular set is
connected. If \(D_h^2A(x_h^{0},z_0)=0\), the point is not a horizontal
extremum.
\item[\rm (ii)] There are local analytic coordinates \((r,t,z)\)
preserving height, an analytic function \(\alpha\), and
\(\delta\in\{-1,1\}\) such that
\begin{equation}\label{eq:fold}
 \crit=\{r=0\},\qquad
 A=\alpha(z)+\delta r^2,\qquad |\nabla_h r|>0 .
\end{equation}
\end{enumerate}
The isolated critical points on each such slice form a locally finite set.
\end{lemma}

\begin{proof}
A vertical line on which \(b\) is not identically zero exists.
Its zeros contain all heights of constant slices and form a discrete set.

\smallskip
\noindent\textbf{Step I. Vanishing horizontal Hessian.}
At a point of a nonconstant slice where \(b=D_h^2A=0\), the first
nonconstant term in the horizontal Taylor expansion of \(A\) has
some finite degree \(m\ge3\). For each such \(m\) set
\[
 S_m=\left\{(x_h,z):
   \partial_h^\gamma A=0\ \ (1\le|\gamma|<m),\quad
   \sum_{|\gamma|=m}|\partial_h^\gamma A|^2>0\right\}.
\]
At each point of \(S_m\) one derivative of order \(m-1\) has
a nonzero horizontal gradient. In coordinates \(x_h=(x,t)\), its
zero set is locally a graph \(x=\phi(t,z)\). Shrink the box to
keep a derivative of order \(m\) nonzero and use a countable cover
of \(S_m\) by these boxes. On each graph apply Lemma~\ref{lem:zero}
to the analytic function
\[
 D(t,z)=\sum_{1\le|\gamma|<m}
       \big|\partial_h^\gamma A(\phi(t,z),t,z)\big|^2 .
\]
Discarding the countable exceptional sets for all the boxes and
all \(m\ge3\), each remaining point of \(S_m\) lies on an analytic
section \(c(z)=(\phi(t(z),z),t(z))\) in \(S_m\).

Put \(y=x_h-c(z)\), \(\widetilde b(y,z)=b(c(z)+y,z)\), and
\[
 P_m(y,z)=\sum_{|\gamma|=m}
       \frac{\partial_h^\gamma A(c(z),z)}{\gamma!}y^\gamma .
\]
The polynomial is homogeneous, nonzero, and satisfies
\[
 A(c(z)+y,z)-A(c(z),z)=P_m(y,z)+O(|y|^{m+1}),\qquad
 \widetilde b(y,z)=\nabla_yP_m(y,z)+O(|y|^m).
\]
The coefficients of degrees below \(m-1\) in \(\widetilde b\)
vanish identically along the section. Thus, with \(y\) fixed,
\(\partial_z\widetilde b,\partial_{zz}\widetilde b=O(|y|^{m-1})\).
The original vertical derivative and its square become
\begin{equation}\label{eq:moving-operator}
 \begin{aligned}
 L&=\partial_z-c'(z)\cdot\nabla_y,\\
 L^2&=\partial_{zz}-2c'\cdot\nabla_y\partial_z
      -c''\cdot\nabla_y+(c'\cdot\nabla_y)^2.
 \end{aligned}
\end{equation}
In these coordinates \eqref{eq:vort} is
\[
 -\Delta_y\widetilde b-L^2\widetilde b
 +u_h(c(z)+y,z)\cdot\nabla_y\widetilde b
 +u_3(c(z)+y,z) L\widetilde b
 =\bigl[J(D_h u_h)J^{-1}\bigr](c(z)+y,z)\widetilde b.
\]
Here the transport terms, \(c''\cdot\nabla_y\widetilde b\), and
\(c'\cdot\nabla_y\partial_z\widetilde b\) have degree at least
\(m-2\); the remaining terms without two horizontal derivatives
have degree at least \(m-1\). Comparing degree \(m-3\) at \(z_0\)
therefore yields
\begin{equation}\label{eq:leading-elliptic}
 \nabla_y\bigl[\Delta_y+(c'(z_0)\cdot\nabla_y)^2\bigr]
                 P_m(y,z_0)=0.
\end{equation}
The expression in brackets applied to \(P_m\) is homogeneous of
degree \(m-2>0\), and hence is zero. Set
\(E=I+c'(z_0)c'(z_0)^{\trans}\). Then
\[
 \eta^{\trans}E\eta=|\eta|^2+|c'(z_0)\cdot\eta|^2>0
 \quad(\eta\ne0),\qquad
 \Pi(\eta)=P_m(E^{1/2}\eta,z_0),\qquad \Delta_\eta\Pi=0.
\]
Every nonzero real homogeneous harmonic polynomial of degree \(m\)
in two variables has the form
\[
 \Pi(\eta)=\operatorname{Re}\bigl(\lambda(\eta_1+i\eta_2)^m\bigr),
 \qquad |\nabla_\eta\Pi(\eta)|=m|\lambda||\eta|^{m-1},
 \qquad \lambda\ne0.
\]
It changes sign, and the invertible change of variables gives
\(\min_{|y|=1}|\nabla_yP_m(y,z_0)|>0\). Continuity of the
coefficients and a uniform Taylor remainder now imply, after shrinking
the interval and radius,
\[
 |b(c(z)+y,z)|\ge c_0|y|^{m-1}\qquad (|y|<r_0)
\]
for positive constants \(c_0,r_0\). The only zeros in this tube lie
on the section, and its regular part is a product of a punctured
disk and an interval in the moving coordinates. It is connected.
The expansion of \(A\), evaluated on rays where \(P_m\) has opposite
signs, excludes a horizontal extremum.

\smallskip
\noindent\textbf{Step II. Nonzero horizontal Hessian.}
After a horizontal rotation write \(x_h=(x,t)\) with
\(A_{xx}\ne0\) at the point. The equation \(A_x=0\) is locally
\(x=\phi(t,z)\). Define the analytic function
\[
 D(t,z)=A_t(\phi(t,z),t,z).
\]
If \(D(\cdot,z_0)\) is not identically zero, the point is isolated
on its slice. In a small box with coordinates \((x-\phi,t,z)\) the
zero set lies in the middle plane and omits an open patch of that
plane. Both open half-boxes are connected through the patch, and
each remaining regular point on the plane can be joined to either
half-box. This proves connectedness in three dimensions.

Choose a countable family of these charts covering the critical
points where the horizontal Hessian is nonzero. In a chart with
\(D\not\equiv0\), the heights for which \(D(\cdot,z)\equiv0\) lie
in the zero set of a nontrivial analytic coefficient in its expansion
in \(t\). Discard these heights. A nonisolated zero at a remaining
height thus lies in a chart with \(D\equiv0\). In that chart
\[
 \partial_t A(\phi(t,z),t,z)=A_x\phi_t+A_t=0,
 \qquad A(\phi(t,z),t,z)=\alpha(z).
\]
Taylor's formula gives
\[
 \begin{aligned}
 A(x,t,z)-\alpha(z)&=(x-\phi(t,z))^2U(x,t,z),\\
 U(x,t,z)&=\int_0^1(1-\theta)
 A_{xx}(\phi(t,z)+\theta(x-\phi(t,z)),t,z)\dd\theta .
 \end{aligned}
\]
Here \(U\) is analytic and nonvanishing after shrinking the box,
since \(U(\phi(t,z),t,z)=A_{xx}(\phi(t,z),t,z)/2\ne0\).
Taking \(\delta=\sgn U\) and \(r=(x-\phi)|U|^{1/2}\) proves
\eqref{eq:fold}; indeed \(\partial_xr=|U|^{1/2}>0\) on \(r=0\).
Finally, an accumulation point of isolated zeros in a compact subset
of a retained slice would be a critical point of neither type.
\end{proof}

\subsection{The two types of critical surface}
Work in a product box as in \eqref{eq:fold}. At fixed height,
\(d_hA=2\delta r\,d_hr\). On \(r\ne0\), \eqref{eq:parallel}
therefore gives \(\partial_t u_3=0\) with \(r,z\) fixed.
Analyticity extends this equality across \(r=0\). Also,
\[
 \partial_tX=u_3\partial_tA=0,\qquad
 \partial_rX=2\delta r u_3.
\]
Consequently
\begin{equation}\label{eq:fold-data}
 \begin{aligned}
 u_3&=f(r,z)=\sum_{\ell\ge0}f_\ell(z)r^\ell,\\
 X&=\beta(z)+2\delta\sum_{\ell\ge0}
               \frac{f_\ell(z)}{\ell+2}r^{\ell+2},\\
 Q|_{r=0}&=Q_*(z)=\alpha'(z)-\beta(z).
 \end{aligned}
\end{equation}
The last identity uses \(A_z=\alpha'+2\delta r r_z\) at fixed \(x_h\).
For any local section \(c(z)\) of \(r=0\),
\[
 \begin{aligned}
 H&=2\delta\nabla_hr(\nabla_hr)^{\trans},&
 \tr H&=2\delta|\nabla_hr|^2,\\
 \nabla_hr\cdot c'&=-r_z,&
 (c')^{\trans}Hc'&=2\delta(\nabla_hr\cdot c')^2=2\delta r_z^2.
 \end{aligned}
\]
Since \(Q(c(z),z)=Q_*(z)\), \eqref{eq:critical} gives
\begin{equation}\label{eq:wall}
 Q_*'=-2\delta\big(|\nabla_h r|^2+r_z^2\big),\qquad -\delta Q_*'>0 .
\end{equation}
All quantities on the right are evaluated on \(r=0\); the term
\(r_z^2\) comes from the motion of this surface.

We call the surface \emph{even} in the box if all odd coefficients
of \(f\) vanish identically. Then \(u_3\) is analytic in \(r^2,z\).
Otherwise we call it a \emph{branch surface}. Let \(2m+1\) be the
first odd index with \(f_{2m+1}\not\equiv0\). Outside the discrete
zero set of this coefficient, the two sides have distinct branches
as functions of \(A\). The distinction is intrinsic. On an overlap
at a surface point the nonzero Hessian eigenvalue fixes \(\delta\),
and the trace of \(A\) fixes \(\alpha\). The two transverse
coordinates have the same square and hence agree up to a constant
sign locally.

\begin{definition}[Good heights]\label{def:good}
Fix a countable cover of the surface patches by the product charts
above. From the heights retained in Lemma~\ref{lem:critical-set}
remove the zeros of the first nontrivial odd coefficient in each
branch chart. For each pair of charts \(i,j\) with a common height
interval, remove the zeros of \(\alpha_i-\alpha_j\) if this difference
is not identically zero there. Do the same for \(\beta_i-\beta_j\).
Write \(\good\) for the remaining set of heights.
\end{definition}

Every removed set is discrete on an interval, and the family of
charts and pairs of charts is countable. Thus \(\R\setminus\good\)
is countable. At any \(z_0\in\good\),
\begin{equation}\label{eq:coincidence}
 (\alpha_i,\beta_i)(z_0)=(\alpha_j,\beta_j)(z_0)
 \quad\Longrightarrow\quad Q_{*,i}'(z_0)=Q_{*,j}'(z_0).
\end{equation}
Indeed, equality of each component at \(z_0\) forces its analytic
difference to vanish identically near \(z_0\). Hence
\[
 \alpha_i''(z_0)=\alpha_j''(z_0),\qquad
 \beta_i'(z_0)=\beta_j'(z_0),\qquad Q_*'=\alpha''-\beta'.
\]
In what follows,
localizations of surface charts always mean restrictions of the
fixed countable family.

\subsection{Choosing the sign in three dimensions}
The sign is chosen on the three-dimensional regular set, so it is
compatible with the vertical differentiation in \eqref{eq:target}.

\begin{lemma}\label{lem:sign}
There exists a locally constant map
\(\eps:\reg\to\{-1,1\}\) with the following property. In each
surface chart at a good height the signs on the two regular sides
agree at an even surface and are opposite at a branch surface.
\end{lemma}
\begin{proof}
\proofstep{Step I. Signs of the reduced denominators.}
On \(\reg\) define
\[
 \T=\frac{b\cdot\nabla_h}{|b|^2},\qquad R_j=\T^j u_3,\quad j\ge1.
\]
More explicitly, with \(D=|b|^2\),
\[
 R_j=\frac{N_j}{D^{2j-1}},\qquad N_1=b\cdot\nabla_h u_3,\qquad
 N_{j+1}=D\,b\cdot\nabla_hN_j-(2j-1)N_jb\cdot\nabla_hD.
\]
Thus \(N_j,D\) are real analytic on \(\R^3\).
Lemma~\ref{lem:denominator} in Appendix~\ref{sec:appendix} gives a
locally constant sign \(\eps_j\) on \(\reg\) that agrees, up to
a fixed local sign, with the sign of the reduced denominator.
For \(R_j\equiv0\) take \(\eps_j=1\).

\proofstep{Step II. The sign across a critical surface.}
In a chart \eqref{eq:fold}, for functions of \(r,z\),
\[
 \T=\frac{2\delta r|\nabla_hr|^2}{4r^2|\nabla_hr|^2}\partial_r
     =\frac{1}{2\delta r}\partial_r,\qquad
 \T^j(r^\ell)=(2\delta)^{-j}
       \prod_{k=0}^{j-1}(\ell-2k)\,r^{\ell-2j}.
\]
At an even surface \(u_3=g(r^2,z)\), so
\(R_j=\delta^j\partial_a^jg(a,z)|_{a=r^2}\) is analytic across
the surface. Its reduced denominator is a unit, and the two signs
agree. At a branch surface fix \(z_0\in\good\) and let \(2m+1\)
be the first nontrivial odd index in \eqref{eq:fold-data}.
Every even power below \(2j\) is annihilated by the displayed
product. The lowest surviving power for \(j\ge m+1\) is therefore
\(r^{2m+1-2j}\), and
\begin{equation}\label{eq:pole}
 \begin{split}
 R_j&=r^{-(2j-2m-1)}V_j(r,z),\\
 V_j(0,z_0)&=(2\delta)^{-j} f_{2m+1}(z_0)
               \prod_{k=0}^{j-1}(2m+1-2k)\ne0 .
 \end{split}
\end{equation}
Every higher surviving term gives a positive power of \(r\) after
this factorization. Thus \(V_j\) is analytic and nonvanishing near
the point, since \(f_{2m+1}(z_0)\ne0\) and every factor in the
product in \eqref{eq:pole} is an odd nonzero integer. The
reduced denominator is an odd power of \(r\) times a unit, so
\(\eps_j\) changes sign across the surface.

\proofstep{Step III. A single sign for all surface charts.}
Enumerate the connected components of the open set \(\reg\) as
\(\reg_1,\reg_2,\ldots\); there are at most countably many because
each contains a rational point. Successive subsequences make
\(\eps_j|_{\reg_1}\), then \(\eps_j|_{\reg_2}\), and so on constant.
A diagonal subsequence \(j_\ell\to\infty\) therefore satisfies
\[
 \eps|_{\reg_i}=\lim_{\ell\to\infty}\eps_{j_\ell}|_{\reg_i}
 \in\{-1,1\},
\]
with eventual equality for every \(i\). The two sides of any one
surface box each lie in a component
of \(\reg\), and their relative signs eventually have the required
values. No uniform upper bound on \(m\) is needed.
\end{proof}

\subsection{Horizontal primitives}
Extend \(\eps\) by zero on \(\crit\). A sign at a critical point
in a formula involving one adjacent region will always refer to
the sign on that region.

\begin{proposition}\label{prop:pot}
For the sign in Lemma~\ref{lem:sign}, the three potentials defined
in Proposition~\ref{prop:key} satisfy \(s\in C_0(\R^3)\cap\Lip(\R^3)\), \(Y\in C_0(\R^3)\)
and \(P\) is bounded and tends to zero at spatial infinity.
They satisfy \eqref{eq:target} in distributions. Both \(s\) and
\(Y\) are \(C^1\) in \(x_h\) on every slice, with the stated horizontal
gradients. Near every nonconstant slice, \(s\) is \(C^1\) in all
variables, \(P\) is continuous, and
\(\nabla_h P=\eps\nabla_h Q\) holds in horizontal distributions
on each such slice.
\end{proposition}

\begin{proof}
\textbf{Step I. Closed fields.}
The fields \(\eps b\) and \(\eps u_3 b\) are locally Lipschitz.
For instance, for \(x,x'\) in a convex ball \(B\),
\[
 |\eps(x)b(x)-\eps(x')b(x')|
       \le (\Lip_B b)|x-x'|.
\]
If the signs differ, the segment meets \(\crit\) at a point \(q\),
and the estimate follows from
\[
 |\eps(x)b(x)-\eps(x')b(x')|
 \le |b(x)-b(q)|+|b(x')-b(q)|
 \le (\Lip_B b)(|x-q|+|x'-q|).
\]
Equal signs and endpoints in \(\crit\) are immediate. The same
argument applies to \(u_3 b\), which also vanishes on \(\crit\).
The zero set of the nontrivial analytic vector field \(b\)
has three-dimensional measure zero. The weak derivatives of these
Lipschitz products therefore agree almost everywhere with the
ordinary derivatives in \(\reg\). Since
\[
 \curl_hb=0,\qquad
 \curl_h(u_3 b)=\det(\nabla_h u_3,b)+u_3\curl_hb=0,
\]
we obtain
\begin{equation}\label{eq:closed}
 \curl_h(\eps b)=\curl_h(\eps u_3 b)=0,\qquad
 \partial_z(\eps b)=\eps b_z=\eps\nabla_h Q+\eps u_3 b .
\end{equation}
It follows by taking \(\curl_h\) that \(\eps\nabla_h Q\) is also
horizontally curl free in distributions.

\smallskip
\noindent\textbf{Step II. Estimates uniform in the height.}
The estimates in Corollary~\ref{cor:basic} give
\(b\in L^2\cap L^3\) and \(b_z\in L^{3/2}\cap L^2\).
For the products, H\"older's inequality gives
\begin{equation}\label{eq:signed-product-bounds}
 \begin{aligned}
 \|u_3 b\|_{3/2}
 &\le\|u_3\|_6\|b\|_2,\\
 \|(u_3 b)_z\|_{3/2}
 &\le\|(u_3)_z\|_3\|b\|_3+\|u_3\|_6\|b_z\|_2,\\
 \|\nabla_hQ\|_{3/2}
 &\le\|\nabla p\|_{3/2}+\|u\|_6\|\nabla u\|_2,\\
 \|\partial_z\nabla_hQ\|_{3/2}
 &\le\|\nabla^2p\|_{3/2}+\|\nabla u\|_3^2
       +\|u\|_6\|\nabla^2u\|_2.
 \end{aligned}
\end{equation}
The last two lines use
\[
 \nabla_hQ=-\nabla_hp-\sum_{i=1}^3u_i\nabla_hu_i,
 \quad
 \partial_z\nabla_hQ=-\nabla_hp_z
 -\sum_{i=1}^3\bigl((u_i)_z\nabla_hu_i+u_i\nabla_h(u_i)_z\bigr).
\]
The derivative bounds used here follow from
\[
 \|\nabla(u\cdot\nabla u)\|_{3/2}
 \le C\bigl(\|\nabla u\|_3^2+\|u\|_6\|\nabla^2u\|_2\bigr)
\]
and the differentiated pressure and velocity multiplier formulas,
which give \(\nabla^2p,\nabla^3u\in L^{3/2}\).
Thus, for either \(f=u_3 b\) or \(f=\nabla_hQ\),
\[
 f,f_z\in L^{3/2},\qquad b,b_z,f\in C_0(\R^3).
\]
With \(f^*(x_h)=\sup_z|f(x_h,z)|\), the vertical estimates of
Lemma~\ref{lem:horizontal-potential} read
\begin{equation}\label{eq:signed-envelope-bounds}
 \begin{aligned}
 \|b^*\|_{L_h^{5/3}}^{5/3}
 &\le\tfrac53\|b\|_2^{2/3}\|b_z\|_{3/2},\\
 \|f^*\|_{L_h^{3/2}}^{3/2}
 &\le\tfrac32\int_{\R^3}|f|^{1/2}|f_z|\dx
 \le\tfrac32\|f\|_{3/2}^{1/2}\|f_z\|_{3/2}.
 \end{aligned}
\end{equation}
Apply the kernel estimate of that lemma to
\[
 s=T_h(\eps b),\qquad Y=T_h(\eps u_3 b),\qquad
 P=T_h(\eps\nabla_h Q).
\]
For example, for \(1<r<2\) and \(L>0\),
\[
 |T_h(\eps f)(x_h,z)|
 \le CL\sup_{|k-x_h|<L}|f(k,z)|
       +C_rL^{1-2/r}\|f^*\|_{L_h^r}.
\]
Use \(r=5/3\) for \(s\) and \(r=3/2\) for \(Y,P\).
The choice \(L=1\) proves boundedness. Since \(1-2/r<0\), first
taking \(L\) large and then \(|(x_h,z)|\) large proves uniform decay.
Continuity of \(\eps b,\eps u_3 b\) also gives continuity of \(s,Y\).

Testing with products and using Fubini gives vanishing horizontal
curls on almost every slice. For any of the three fields \(V\),
Calder\'on--Zygmund boundedness and the definition of \(T_h\) yield
\[
 W:=\nabla_hT_hV-V\in L_h^r,\qquad
 \diver_hW=0,\qquad\curl_hW=0,\qquad\Delta_hW=0,
\]
with \(r=5/3\) for \(V=\eps b\) and \(r=3/2\) for the other two
fields. The harmonic mean-value estimate gives
\( |W(x_h)|\le C R^{-2/r}\|W\|_{L_h^r}\to0\) as \(R\to\infty\).
Hence \(\nabla_hT_hV=V\) on those slices.

Finally, for \(\varphi\in C_c^\infty(\R^3)\), we have
\[
 \begin{aligned}
 \langle s_z,\varphi\rangle
 &=-\langle\eps b,T_h^*\varphi_z\rangle
   =\langle\eps b_z,T_h^*\varphi\rangle\\
 &=\langle T_h(\eps\nabla_hQ)+T_h(\eps u_3 b),\varphi\rangle.
 \end{aligned}
\]
Indeed, \(T_h^*\varphi=O((1+|x_h|)^{-1})\) lies in
\(L_h^{5/2}\cap L_h^3\) locally in \(z\), so horizontal cutoffs
justify the integration by parts using
\eqref{eq:signed-envelope-bounds} and \(\eps b_z\in L^{3/2}\).
This proves \eqref{eq:target}. In particular,
\[
 \|\nabla_hs\|_\infty\le\|b\|_\infty,\qquad
 \|s_z\|_\infty\le\|P\|_\infty+\|Y\|_\infty,
\]
so the continuous representative of \(s\) is Lipschitz.

\smallskip
\noindent\textbf{Step III. Representatives at a prescribed height.}
Let \(z_0\) be a nonconstant height. For almost every \(k\),
\(b(k,z_0)\ne0\), whence \(\eps(k,z)\to\eps(k,z_0)\) as \(z\to z_0\).
In the formula for \(P\) let \((x_h,z)\to(x_h^{0},z_0)\). The integral on
\(|k-x_h^{0}|<\eta\) is uniformly \(O(\eta\|\nabla_hQ\|_\infty)\)
if \(|x_h-x_h^{0}|<\eta/2\). For \(R>2|x_h-x_h^{0}|\), the integral on
\(|k-x_h^{0}|>R\) is bounded by
\(C R^{-1/3}\|(\nabla_hQ)^*\|_{L_h^{3/2}}\).
On the intervening annulus dominated convergence applies. Thus \(P\)
is jointly continuous near every nonconstant slice, since these
heights form an open set. By \eqref{eq:target}, \(s\) is \(C^1\) there.

Test the horizontal identities against a smooth function of compact
support in \(x_h\) and approach \(z_0\) through the full measure set of
Step~II. The preceding continuity and dominated convergence give the
identities on this particular slice. Since \(\eps b,\eps u_3 b\) are
continuous everywhere, the identities for \(s,Y\) extend to every
height and give classical horizontal gradients. At a constant slice
\(P\) is assigned its value from the integral formula. The proof never
uses continuity of \(P\) across such a slice.
\end{proof}

\subsection{Comparison on a horizontal plane}\label{sec:comparison}

We prove \eqref{eq:mainLip} and retain the derivatives of the
additive constants in the local pressure representations.

\subsubsection{Pressure differences relative to a fixed line}
Fix \(z_0\in\good\) and \(y\in\R^2\) with \(b(y,z_0)\ne0\). Define
\[
 P^y(x_h,z)=P(x_h,z)-P(y,z).
\]
By taking a sufficiently small interval about \(z_0\), we can keep
\(y\) regular on all the slices in the interval.

\begin{lemma}[Local pressure representation]\label{lem:offset}
Near every regular point of the slice \(z=z_0\) there is a
three-dimensional neighborhood on which
\begin{equation}\label{eq:offset}
 P^y(x_h,z)=eQ(x_h,z)+d(z)
\end{equation}
for a constant sign \(e\) and a real analytic function \(d\).
The same assertion holds near an isolated critical point and near
an even surface, with \(e\) the common sign on the neighboring
regular set. Near a branch surface there is one representation
on each side.
\end{lemma}
\begin{proof}
Near \(y\), with \(e=\eps(y,z_0)\),
\[
 \nabla_h(P^y-eQ)=0,\qquad
 P^y(x_h,z)=e\bigl(Q(x_h,z)-Q(y,z)\bigr),\qquad
 d(z)=-eQ(y,z).
\]
The horizontal plane remains path
connected after removal of its locally finite set of isolated
critical points. Join \(y\) to a given regular point by a path
in this complement. Cover the path by a finite chain of regular
boxes and surface boxes supplied by Lemma~\ref{lem:critical-set}.
The boxes may be chosen with connected horizontal sections, and
each side of a surface box also has connected horizontal sections.

In each consecutive overlap choose a regular point of the slice.
There are finitely many such points. On a common smaller interval
about \(z_0\), their horizontal coordinates stay in the respective
overlaps and remain regular. If \(q_i\) is such a fixed point,
the known representation determines the next constant by
\[
 d_{i+1}(z)=P^y(q_i,z)-e_{i+1}Q(q_i,z)
          =d_i(z)+(e_i-e_{i+1})Q(q_i,z).
\]
It is analytic in \(z\). The weak horizontal gradient identity from
Proposition~\ref{prop:pot} and continuity propagate this representation
throughout the same side of the next box on every nearby slice.
At a surface, the two traces satisfy
\(e_1Q_*+d_1=e_2Q_*+d_2\), so continuity of \(P^y\) gives
\begin{equation}\label{eq:transfer}
 d_2(z)-d_1(z)=(e_1-e_2)Q_*(z).
\end{equation}
By \eqref{eq:fold-data} this gives an analytic representation on the
other side as well. The argument determines a germ in the variable
\(z\), since the same finite chain works for all the nearby heights.
Two paths ending at the same regular point determine the same germ,
as both yield \(P^y-eQ\) on the common regular neighborhood.

Near an isolated zero the sign is constant on the local regular set
by Lemma~\ref{lem:critical-set}. In a smaller box the full horizontal
distributional gradient of \(P^y-eQ\) vanishes on every nearby slice.
Indeed, the zero set has planar measure zero on each nonconstant
slice. The value of \(d\) is fixed by a regular point of that box.
The argument for an even surface is identical.
\end{proof}

Where \eqref{eq:offset} has a single representation, define
\begin{equation}\label{eq:C}
 \off_y(x_h)=d'(z_0),\qquad
 \off_y(y)=-\eps(y,z_0)Q_z(y,z_0).
\end{equation}
We suppress \(z_0\) in this notation. For every fixed point with a
single local representation,
\[
 \left.\partial_zP^y(x_h,z)\right|_{z=z_0}
       =eQ_z(x_h,z_0)+\off_y(x_h).
\]
Only the difference \(P^y\) is differentiated; no derivative of
\(P(y,z)\) by itself is needed.

At a branch surface let \(\lambda=s|_{r=0}\) on the fixed slice.
This is a single value on the chart because \(\nabla_hs=0\)
on its connected critical curve. Let \(e_r\) be the sign on \(r>0\).
The sign on \(r<0\) is \(-e_r\), and integrating
\(\partial_rs=2e\delta r\) from \(r=0\) gives
\[
 s-\lambda=\begin{cases}
 e_r\delta r^2,&r>0,\\
 -e_r\delta r^2,&r<0.
 \end{cases}
\]
Thus
\begin{equation}\label{eq:unfold}
 s-\lambda=\pm r|r|,\qquad A=\alpha+\delta|s-\lambda|.
\end{equation}
Label the sides by \(s<\lambda\) and \(s>\lambda\), respectively.
Then \(e_-=-\delta\), \(e_+=\delta\), and
\(d_+-d_-=(e_--e_+)Q_*=-2\delta Q_*\).
Differentiate this identity in \(z\) on the two fixed physical
sides and use \eqref{eq:wall} to obtain
\begin{equation}\label{eq:jump}
 \off_{y,+}-\off_{y,-}
   =-2\delta Q_*'(z_0)=2|Q_*'(z_0)|
   =4\big(|\nabla_h r|^2+r_z^2\big)>0 .
\end{equation}
The jump is that of the derivative of the additive constant.
The difference \(P^y\) itself remains continuous.

\subsubsection{Continuation in a single real variable}
Fix \(z_0\in\good\) and \(y\) with \(b(y,z_0)\ne0\).
Write \(a=s(x_h,z_0)\) and consider the
local scalar representations
\[
 (u_3,A,X,Y,\off_y)=(\wfun(a),\afun(a),\xfun(a),\yfun(a),\cfun(a)).
\]
On a regular box \(A=e s+\mathrm{const}\) on the fixed slice,
so \(a\) is an analytic horizontal coordinate. In a sufficiently
small coordinate rectangle the other horizontal coordinate is
tangent to the level sets of \(A\). By \eqref{eq:parallel} the
function \(u_3\) is constant along that coordinate. The first four
representations are analytic, the last one is constant, and
\begin{equation}\label{eq:rules}
 \afun'=e,\qquad \xfun'=e\wfun,\qquad \yfun'=\wfun .
\end{equation}
At an even surface, write \(u_3=g(r^2,z)\). Since
\(a-\lambda=e\delta r^2\), both physical sides give
\[
 \begin{aligned}
 \wfun(a)&=g(e\delta(a-\lambda),z_0),&
 \afun(a)&=\alpha(z_0)+e(a-\lambda),\\
 \xfun(a)&=\beta(z_0)+e\int_\lambda^a\wfun(q)\dd q,&
 \yfun(a)&=Y|_{r=0}+\int_\lambda^a\wfun(q)\dd q.
 \end{aligned}
\]
These formulas extend analytically to a small open interval about
\(\lambda\), and \(\cfun\) is constant there.
Values in the extended interval outside the physical range are used
only for uniqueness.

In a branch chart the interval contains a single branch value
\(\lambda\) in its interior. The first four functions are continuous
at \(\lambda\) and satisfy \eqref{eq:rules} on either side. By
\eqref{eq:unfold} and \eqref{eq:fold-data},
\begin{align}
 \afun(a)&=\alpha(z_0)+\delta|a-\lambda|,
       &\xfun(\lambda)&=\beta(z_0),\label{eq:AXtrace}\\
 \wfun(\lambda+t^2)&=f_0(t),
       &\wfun(\lambda-t^2)&=f_0(-t)\qquad(0<t\ll1),\label{eq:Wtrace}
\end{align}
where \(f_0\) is one real analytic germ, either \(f(t,z_0)\) or
\(f(-t,z_0)\). It has a nonzero odd part by the choice of \(\good\).
The last function \(\cfun\) has two one-sided constants with jump
\eqref{eq:jump}. We leave it undefined at the branch value itself.

\begin{lemma}[Uniqueness of continuation]\label{lem:glue}
Fix \(z_0\in\good\). Suppose that two open intervals carry
representations as above on the slice \(z=z_0\), each
with finitely many branch values, all arising from actual branch
charts on the fixed slice. If the five representations agree on
a nonempty open subinterval of their intersection, then they agree
throughout the intersection, including the locations and sizes of
all jumps. At a branch value this means agreement of the four
continuous functions and of both one-sided values of \(\cfun\).
\end{lemma}
\begin{proof}
First, a branch value is detectable from either side of \(\wfun\).
If an analytic \(H\) in a neighborhood of \(\lambda\) agreed with
one side, \eqref{eq:Wtrace} would give
\(f_0(\pm t)=H(\lambda\pm t^2)\) for small \(t>0\).
Uniqueness of analytic germs in \(t\) would force \(f_0\) to be
even, a contradiction.

Starting on an interval of agreement, extend in either direction
within the intersection. Up to the first branch value, equality
follows by analytic uniqueness and constancy of \(\cfun\).
If one representation encounters a branch value in the interior of
the intersection, so must the other. Otherwise the latter supplies
the one-sided extension just excluded.

Suppose for definiteness that the representations agree immediately
to the left of a common branch value \(\lambda\). Three observations
give agreement immediately to its right.
\begin{enumerate}
\item[\rm (i)] The values of \(f_0(-t)\) for small \(t>0\) determine
the analytic germ of \(f_0\), and hence the right side of \(\wfun\).
\item[\rm (ii)] The left slope of \(\afun\) and its limit determine
\(-\delta\) and \(\alpha(z_0)\). Equation \eqref{eq:AXtrace} gives
the right side of \(\afun\). On that side,
\[
 \xfun(a)=\xfun(\lambda)+\delta\int_\lambda^a\wfun(q)\dd q,
 \qquad
 \yfun(a)=\yfun(\lambda)+\int_\lambda^a\wfun(q)\dd q,
\]
so \(\xfun,\yfun\) also agree.
\item[\rm (iii)] The two physical charts have the same pair
\((\alpha(z_0),\beta(z_0))=(\afun(\lambda),\xfun(\lambda))\).
By \eqref{eq:coincidence} their values of \(Q_*'(z_0)\) agree.
Thus \eqref{eq:jump} gives identical jumps of \(\cfun\).
The left constants agree, so the right constants agree as well.
\end{enumerate}
In the other direction one subtracts the same jump. As the
intersection is an interval and the number of branch values is
finite, the argument terminates.
\end{proof}

\subsubsection{Comparison between arbitrary endpoints}
Let \(\Lambda(z_0)\) be the set of distinct values of \(s\) on all
branch charts of the fixed slice. The pair \((A,X)\) in
Lemma~\ref{lem:glue} identifies the weight attached to each value.

\begin{proposition}[Horizontal comparison]\label{prop:comparison}
For \(z_0\in\good\) the number
\[
 \rho(\lambda,z_0)=2|Q_*'(z_0)|,\qquad \lambda\in\Lambda(z_0),
\]
is independent of the physical chart realizing \(\lambda\).
For regular points \(k,x_h\) with \(s(k,z_0)<s(x_h,z_0)\),
\begin{equation}\label{eq:comparison}
 \off_y(x_h)-\off_y(k)
  =\sum_{\substack{\lambda\in\Lambda(z_0)\\
         s(k,z_0)<\lambda<s(x_h,z_0)}}\rho(\lambda,z_0)\ge0 .
\end{equation}
This sum is finite. The estimate \eqref{eq:mainLip} holds for all
horizontal points and all heights.
\end{proposition}

\begin{proof}
\proofstep{Step I. Gluing along a finite chain.}
Join the two regular points by a path avoiding the locally finite
set of isolated zeros. Compactness of the path gives a finite chain
of regular and surface boxes \(U_1,\ldots,U_m\), as in
Lemma~\ref{lem:offset}. Consecutive boxes have a regular open subset
in their intersection on this slice. If \(I_i\) is the open interval
carrying the scalar representation of \(U_i\), then
\(\nabla_hs\ne0\) on this subset gives a nonempty open interval of
agreement in \(I_i\cap I_{i+1}\).

Inductively set \(J_1=I_1\) and \(J_{i+1}=J_i\cup I_{i+1}\).
Each \(J_i\) is an interval. The representation already defined on
\(J_i\) has finitely many branch values and agrees with the next one
on an open subinterval of \(J_i\cap I_{i+1}\).
Lemma~\ref{lem:glue} makes them agree on this entire intersection.
Thus there is one representation on
\(J_m=\bigcup_{i=1}^mI_i\), with a finite set of branch values.

Any two branch boxes can be connected by such a chain, using
regular points in them as endpoints. If their branch values agree,
the representations on the two intervals agree near that value;
Lemma~\ref{lem:glue} then gives equal jumps
\(2|Q_*'(z_0)|\). This proves that \(\rho(\lambda,z_0)\) is well
defined. A regular point cannot have a branch value: its analytic
representation, glued by a chain to a branch chart with that value,
would give the one-sided analytic extension excluded in the proof
of Lemma~\ref{lem:glue}.

\proofstep{Step II. Telescoping of the pressure jumps.}
For the chain of \(m\) boxes put \(a_0=s(k,z_0)\),
\(a_m=s(x_h,z_0)\), and choose \(a_i\) as the value at a regular point
in the overlap of the \(i\)-th and \((i+1)\)-st boxes. Write
\(\Lambda_*\) for the finite set of branch values of the chain.
For a constant \(C_*\), its pressure constant has the form
\[
 \cfun(a)=C_*+\sum_{\lambda\in\Lambda_*}
              \rho(\lambda,z_0)\ind_{\{a>\lambda\}}
 \qquad(a\in J_m\setminus\Lambda_*).
\]
Consequently
\begin{equation}\label{eq:telescoping}
 \off_y(x_h)-\off_y(k)
 =\sum_{\lambda\in\Lambda_*}\rho(\lambda,z_0)
   \sum_{i=1}^m
   \bigl(\ind_{\{a_i>\lambda\}}-\ind_{\{a_{i-1}>\lambda\}}\bigr).
\end{equation}
For each \(\lambda\), the inner sum is exactly
\[
 \sum_{i=1}^m
  \bigl(\ind_{\{a_i>\lambda\}}-\ind_{\{a_{i-1}>\lambda\}}\bigr)
 =\ind_{\{a_m>\lambda\}}-\ind_{\{a_0>\lambda\}}
 =\ind_{\{a_0<\lambda<a_m\}}.
\]
Here \(a_0<a_m\), and neither endpoint is a branch value.
Thus reversals cancel through endpoint differences, with no bound
needed on the number of crossings of the physical path.

\proofstep{Step III. Finiteness of the full branch sum.}
To include every branch value strictly between \(a_0\) and \(a_m\),
extend the chain from its last box to any chart realizing such a
value. The original interval contains \([a_0,a_m]\).
Lemma~\ref{lem:glue} prevents the extension from introducing a new
branch value inside that interval. Therefore
\[
 \Lambda(z_0)\cap(a_0,a_m)=\Lambda_*\cap(a_0,a_m),
\]
which proves both \eqref{eq:comparison} and finiteness of its sum.

\proofstep{Step IV. The global Lipschitz estimate.}
Every scalar value between \(a_0\) and \(a_m\) is attained on the
physical path by continuity. Thus \(|\wfun|\le\|u_3\|_\infty\) on
this range, including any part initially described by an analytic
extension at an even surface. Piecewise integration of
\eqref{eq:rules} over the finitely many scalar subintervals gives
\[
 \begin{aligned}
 Y(x_h,z_0)-Y(k,z_0)&=\int_{a_0}^{a_m}\wfun(a)\dd a,\\
 |Y(x_h,z_0)-Y(k,z_0)|&\le\|u_3\|_\infty|a_m-a_0|.
 \end{aligned}
\]
If \(a_0=a_m\), the same continuation argument gives equal values
of \(Y\). Density of regular points and continuity prove
\eqref{eq:mainLip} on the whole slice. Finally, \(\good\) is dense
and \(s,Y\) are jointly continuous, so the estimate holds at every
height.
\end{proof}

\begin{corollary}[Scalar representation on each slice]\label{cor:scalar-representation}
For every \(z\in\R\), let \(I_z=\overline{s(\R^2,z)}\).
There is a unique \(K\)-Lipschitz function \(\Phi_z:I_z\to\R\)
such that
\begin{equation}\label{eq:scalar-representation}
 Y(x_h,z)=\Phi_z(s(x_h,z))\quad(x_h\in\R^2),\qquad
 \Phi_z(0)=0,\qquad |\Phi_z(a)|\le K|a|\quad(a\in I_z).
\end{equation}
Here \(K=\|u_3\|_\infty\), and \(I_z\) is a compact interval
containing zero, possibly the singleton \(\{0\}\).
\end{corollary}
\begin{proof}
Continuity and boundedness of \(s\) make \(I_z\) a compact interval;
horizontal decay gives \(0\in I_z\). Define
\(\Phi_z(s(x_h,z))=Y(x_h,z)\). Estimate \eqref{eq:mainLip} makes this
definition independent of \(x_h\) and \(K\)-Lipschitz on the attained
range. It has a unique continuous extension to its closure.
Taking \(|x_h|\to\infty\) gives \(\Phi_z(0)=0\), and the last bound
follows from the Lipschitz estimate.
\end{proof}

\begin{corollary}[The upper endpoint]\label{cor:upper}
Let \(c\) be a horizontal maximum point of \(s(\cdot,z_0)\) at
\(z_0\in\good\). In a neighborhood of \((c,z_0)\) the regular
set has a common sign \(e\), and at the point
\begin{equation}\label{eq:hessian}
 H=D_h^2A\ne0,\qquad eH\le0,\qquad
 -e\tr H=|\Delta_h A|>0 .
\end{equation}
If \(k\) is regular and \(s(k,z_0)<s(c,z_0)\), then
\eqref{eq:comparison} holds with \(x_h=c\), still with a finite sum.
\end{corollary}
\begin{proof}
Since \(\nabla_h s=\eps b\), the maximum is a zero of \(b\).
By \eqref{eq:unfold} a branch surface cannot contain a local
maximum. At a zero with vanishing Hessian, the regular set is
locally connected and \(s-s(c,z_0)=e(A-A(c,z_0))\) on the slice.
Lemma~\ref{lem:critical-set} excludes a maximum there as well.
The remaining possibilities are an isolated zero with nonzero
Hessian or an even surface. In either case there is a common local
sign and \(s-s(c,z_0)=e(A-A(c,z_0))\). The second derivative test
gives \(eH\le0\). Its eigenvalues are nonpositive and at least one
is strictly negative; hence
\(e\tr H<0\) and \(-e\tr H=|\Delta_hA|>0\).

Choose a unit vector \(\xi\) with \(e\xi^{\trans}H\xi<0\).
Writing \(M=s(c,z_0)\), Taylor's formula yields
\[
 \begin{aligned}
 s(c+\tau\xi,z_0)
 &=M+\tfrac12e\xi^{\trans}H\xi\,\tau^2+O(\tau^3),\\
 \frac{d}{d\tau}s(c+\tau\xi,z_0)
 &=e\xi^{\trans}H\xi\,\tau+O(\tau^2)<0
 \end{aligned}
\]
for small \(\tau>0\). These points are regular, so some
\(\eta>0\) satisfies \(\Lambda(z_0)\cap(M-\eta,M)=\varnothing\).
Choose \(\tau\) small enough that
\(s(k,z_0)<s(c+\tau\xi,z_0)\) and apply \eqref{eq:comparison}.
The local constant satisfies \(\off_y(c+\tau\xi)=\off_y(c)\), and
the branch set between the two endpoint values is unchanged when
the upper value is replaced by \(M\). Hence
\[
 \off_y(c)-\off_y(k)
 =\sum_{\substack{\lambda\in\Lambda(z_0)\\s(k,z_0)<\lambda<M}}
        \rho(\lambda,z_0),
\]
with the same finite sum as for the regular point \(c+\tau\xi\).
\end{proof}

\begin{proof}[Proof of Proposition~\ref{prop:key}]
The analytic representation \eqref{eq:offset} holds with a single
local sign \(e\) near the chosen maximizer \(c\) by
Corollary~\ref{cor:upper}. Holding \(c\) fixed and differentiating
only in height, we obtain from \eqref{eq:lamb}, \eqref{eq:C} and
\eqref{eq:comparison},
\begin{equation}\label{eq:exact-key}
 \begin{aligned}
 \left.\partial_z P^y(c,z)\right|_{z=t}
 &=eQ_z(c,t)+\off_y(c)\\
 &=-e\Delta_h A(c,t)+\off_y(y)
  +\sum_{\substack{\lambda\in\Lambda(t)\\s(y,t)<\lambda<s(c,t)}}
           \rho(\lambda,t)\\
 &=|\Delta_h A(c,t)|-\eps(y,t)Q_z(y,t)
  +\sum_{\substack{\lambda\in\Lambda(t)\\s(y,t)<\lambda<s(c,t)}}
           \rho(\lambda,t).
 \end{aligned}
\end{equation}
All weights are positive. This proves \eqref{eq:key}.
Changing the overall sign reverses the order of the two physical
sides in \eqref{eq:unfold}. In the order of increasing \(s\) the
jump in \eqref{eq:jump} remains positive. The proof therefore
applies to either orientation.
\end{proof}

\section{Proofs of Corollary~\ref{lem:convex} and Lemma~\ref{lem:strict}}\label{sec:convexity}

\subsection{The maximum and its one-sided derivatives}

We use the functions \(M,\Max,Y_M,N\) and the interval \(I\) defined
in Section~\ref{sec:proof}.

\proofstep{Step I. Compactness of the maximizing sets.}
Since \(s\) is Lipschitz,
\[
 \begin{aligned}
 M(z)-M(t)
 &\le \sup_{x_h\in\R^2}\big(s(x_h,z)-s(x_h,t)\big)
 \le \Lip(s)|z-t|,\\
 M(t)-M(z)&\le \Lip(s)|z-t|.
 \end{aligned}
\]
Thus \(M\) is Lipschitz. Fix a compact interval \(J\Subset I\) and put
\(\mu=\min_J M>0\). Decay of \(s\) gives \(R>0\) such that
\[
 \sup_{\substack{|x_h|\ge R\\z\in J}}|s(x_h,z)|<\frac\mu2.
\]
Consequently, for every \(z\in J\), the supremum defining \(M(z)\)
is attained in \(\overline{B_R}\), and \(\Max(z)\) is a nonempty
compact subset of that disk. If \(z_n\to z\) in \(J\),
\(c_n\in\Max(z_n)\), and \(c_n\to c\) along a subsequence, then
\[
 s(c,z)=\lim_{n\to\infty}s(c_n,z_n)
       =\lim_{n\to\infty}M(z_n)=M(z),
 \qquad c\in\Max(z).
\]

\proofstep{Step II. The common transport value at maximizers.}
For \(c,d\in\Max(z)\), \eqref{eq:mainLip} gives
\[
 |Y(c,z)-Y(d,z)|\le K|s(c,z)-s(d,z)|=0.
\]
This verifies that \(Y_M(z)\) is well defined. For the sequence above,
continuity of \(Y\) gives
\[
 Y_M(z_n)=Y(c_n,z_n)\longrightarrow Y(c,z)=Y_M(z)
\]
along every convergent subsequence of the maximizing points.
Compactness supplies such a further subsequence from any subsequence,
so \(Y_M\) is continuous on \(I\). For \(c\in\Max(z)\), sending
\(|x_h|\to\infty\) in \eqref{eq:mainLip} gives
\[
 |Y_M(z)|
 =\lim_{|x_h|\to\infty}|Y(c,z)-Y(x_h,z)|
 \le K\lim_{|x_h|\to\infty}|s(c,z)-s(x_h,z)|=KM(z),
\]
which is \eqref{eq:YM}. Hence, for \(z,t\in J\),
\[
 |N(z)-N(t)|
 \le\left(\Lip(s)+\sup_J|Y_M|\right)|z-t|,
\]
and \(N\) is locally Lipschitz on \(I\).

\proofstep{Step III. The one-sided derivatives.}
Every slice with height in \(I\) is nonconstant. Indeed,
\(b(\cdot,z)\equiv0\), together with
\(\nabla_hs=\eps b\) and horizontal decay, would give
\(s(\cdot,z)\equiv0\) and \(M(z)=0\). Proposition~\ref{prop:key}
therefore gives \(s\in C^1\) and continuous \(P\) near each such
slice. In particular, the distributional identity \(s_z=P+Y\)
holds pointwise there.

Fix \(t\in I\), take \(J\Subset I\) with \(t\) in its interior,
and use a disk containing all maximizers on \(J\). For sufficiently
small signed \(r\ne0\), the fundamental theorem of calculus gives
\[
 \begin{aligned}
 s(x_h,t+r)-s(x_h,t)&=r\big(s_z(x_h,t)+e_r(x_h)\big),\\
 e_r(x_h)&=\frac1r\int_0^r
           \big(s_z(x_h,t+\rho)-s_z(x_h,t)\big)\dd\rho,\\
 \sup_{x_h\in\overline{B_R}}|e_r(x_h)|
 &\le\sup_{\substack{x_h\in\overline{B_R}\\|\rho|\le|r|}}
       |s_z(x_h,t+\rho)-s_z(x_h,t)|\longrightarrow0.
 \end{aligned}
\]
For \(c\in\Max(t)\) and \(c_r\in\Max(t+r)\),
\[
 s(c,t+r)-s(c,t)
 \le M(t+r)-M(t)
 \le s(c_r,t+r)-s(c_r,t).
\]
If \(r>0\), division by \(r\) gives
\[
 s_z(c,t)+e_r(c)
 \le\frac{M(t+r)-M(t)}r
 \le s_z(c_r,t)+e_r(c_r).
\]
Choose \(c\) to maximize \(s_z(\cdot,t)\) on \(\Max(t)\).
Every limit point of \(c_r\) as \(r\to0\) belongs to \(\Max(t)\),
so continuity of \(s_z\) yields
\[
 \max_{c\in\Max(t)}s_z(c,t)
 \le\liminf_{r\downarrow0}\frac{M(t+r)-M(t)}r
 \le\limsup_{r\downarrow0}\frac{M(t+r)-M(t)}r
 \le\max_{c\in\Max(t)}s_z(c,t).
\]
If \(r<0\), division reverses the inequalities:
\[
 s_z(c_r,t)+e_r(c_r)
 \le\frac{M(t+r)-M(t)}r
 \le s_z(c,t)+e_r(c).
\]
Choosing \(c\) to minimize \(s_z(\cdot,t)\) and using the same
compactness argument gives
\[
 \min_{c\in\Max(t)}s_z(c,t)
 \le\liminf_{r\uparrow0}\frac{M(t+r)-M(t)}r
 \le\limsup_{r\uparrow0}\frac{M(t+r)-M(t)}r
 \le\min_{c\in\Max(t)}s_z(c,t).
\]
Both one-sided derivatives therefore exist. Since
\(s_z(c,t)=P(c,t)+Y_M(t)\) for every \(c\in\Max(t)\),
\[
 \begin{aligned}
 N'_+(t)&=M'_+(t)-Y_M(t)=\max_{c\in\Max(t)}P(c,t),\\
 N'_-(t)&=M'_-(t)-Y_M(t)=\min_{c\in\Max(t)}P(c,t).
 \end{aligned}
\]
This proves \eqref{eq:one-sided}; in particular,
\(N'_-(t)\le N'_+(t)\) at every \(t\in I\).

\subsection{A convexity criterion with countably many exceptions}

\begin{proof}[Proof of Corollary~\ref{lem:convex}]
\proofstep{Step I. A convex perturbation of the exceptional set.}
The assertion is immediate for a one-point interval. Write the interval
as \([a,b]\), with \(a<b\), and enumerate the exceptional points as
\(t_j\), \(j\ge1\). For a finite exceptional set use
only its available indices, and for the empty set use an empty sum.
For \(\delta>0\) define
\[
 C(t)=\sum_j2^{-j}|t-t_j|,
 \qquad f_\delta(t)=f(t)+\delta\big(t^2+C(t)\big).
\]
The series converges uniformly on \([a,b]\), because
\[
 \sup_{t\in[a,b]}\sum_{j>n}2^{-j}|t-t_j|
 \le(b-a)\sum_{j>n}2^{-j}\longrightarrow0.
\]
Thus \(C\) and \(f_\delta\) are continuous. For every \(t_j\),
the triangle inequality gives
\[
 |t+r-t_j|+|t-r-t_j|-2|t-t_j|\ge0.
\]
Termwise evaluation of the uniformly convergent series shows that
the symmetric second difference of \(C\) is nonnegative. Also,
\[
 (t+r)^2+(t-r)^2-2t^2=2r^2.
\]
At a nonexceptional interior point \(t\) it follows that
\[
 \liminf_{r\downarrow0}
 \frac{f_\delta(t+r)+f_\delta(t-r)-2f_\delta(t)}{r^2}
 \ge2\delta.
\]

\proofstep{Step II. Symmetric differences at exceptional points.}
At an exceptional point \(t_j\), finiteness of the one-sided
derivatives gives, for \(r\downarrow0\),
\[
 \begin{aligned}
 f(t_j+r)-f(t_j)&=r f'_+(t_j)+o(r),\\
 f(t_j-r)-f(t_j)&=-r f'_-(t_j)+o(r),\\
 f(t_j+r)+f(t_j-r)-2f(t_j)
 &=r\big(f'_+(t_j)-f'_-(t_j)\big)+o(r).
 \end{aligned}
\]
The \(j\)-th corner contributes exactly \(2\,2^{-j}r\), and every
other corner contributes a nonnegative quantity. Hence
\[
 \frac{f_\delta(t_j+r)+f_\delta(t_j-r)-2f_\delta(t_j)}{r^2}
 \ge2\delta+
 \frac{f'_+(t_j)-f'_-(t_j)+2\delta\,2^{-j}+o(1)}r
 \longrightarrow+\infty.
\]
We have proved a strictly positive lower symmetric second quotient
at every interior point of \([a,b]\).

\proofstep{Step III. The chord inequality and the limit.}
Fix \(a\le\alpha<\beta\le b\), and let
\[
 \ell(t)=\frac{\beta-t}{\beta-\alpha}f_\delta(\alpha)
        +\frac{t-\alpha}{\beta-\alpha}f_\delta(\beta).
\]
If \(f_\delta-\ell\) were positive somewhere on \((\alpha,\beta)\),
it would attain a positive maximum at some
\(t_0\in(\alpha,\beta)\). For all sufficiently small \(r>0\),
\[
 \begin{aligned}
 f_\delta(t_0+r)+f_\delta(t_0-r)-2f_\delta(t_0)
 &=(f_\delta-\ell)(t_0+r)+(f_\delta-\ell)(t_0-r)
       -2(f_\delta-\ell)(t_0)\\
 &\le0,
 \end{aligned}
\]
contradicting the positive lower symmetric second quotient at
\(t_0\). Thus \(f_\delta\) lies below every chord and is convex.
Finally,
\[
 \|f_\delta-f\|_{L^\infty([a,b])}
 \le\delta\big(\max\{a^2,b^2\}+b-a\big)\longrightarrow0.
\]
Passing to the limit in each chord inequality proves convexity of
\(f\).
\end{proof}

\subsection{Strict convexity of the corrected maximum}

\begin{proof}[Proof of Lemma~\ref{lem:strict}]
Fix \(J_0=[a_1,a_2]\Subset I\), with \(a_1<a_2\), and a constant
\(\kappa\ge0\) such that \(\kappa\le m(t)\) on \(J_0\).
The preliminary assertions and \eqref{eq:YM}--\eqref{eq:one-sided}
were proved above.

\smallskip
\noindent\textbf{Step I. Choice of a fixed reference point.}
Put \(\mu=\min_{J_0}M>0\). For sufficiently large \(R\),
\[
 \sup_{\substack{|x_h|\ge R\\z\in J_0}}|s(x_h,z)|<\frac\mu2.
\]
Choose \(t_0\in J_0\). The analytic field \(b(\cdot,t_0)\) is not
identically zero, so its zero set has empty interior. We can therefore
choose \(y\) at arbitrarily large horizontal distances with
\(b(y,t_0)\ne0\). For each such \(y\),
\[
 s(y,z)<M(z)\quad(z\in J_0),
 \qquad b(y,\cdot)\not\equiv0.
\]
At least one component of \(b(y,\cdot)\) is a nontrivial analytic
function of height. Consequently
\(Z_y=\{t\in J_0:b(y,t)=0\}\) is contained in a discrete zero set
and is countable. Set
\[
 N_y(z)=N(z)-\int_{a_1}^zP(y,\tau)\dd\tau,
 \qquad \gamma_y=\sup_{z\in J_0}|Q_z(y,z)|.
\]
Continuity of \(P\) on these slices gives
\[
 (N_y)'_\pm(t)=N'_\pm(t)-P(y,t),
 \qquad
 (N_y)'_+(t)-(N_y)'_-(t)=N'_+(t)-N'_-(t)\ge0.
\]
Let \(\mathcal E\) be the countable exceptional set in
Proposition~\ref{prop:key}, and fix
\(t\in(a_1,a_2)\setminus(\mathcal E\cup Z_y)\).

\smallskip
\noindent\textbf{Step II. A positive jump in the one-sided derivatives.}
If \(N'_+(t)>N'_-(t)\), then
\[
 \begin{aligned}
 N_y(t+r)-N_y(t)&=r\big(N'_+(t)-P(y,t)\big)+o(r),\\
 N_y(t-r)-N_y(t)&=-r\big(N'_-(t)-P(y,t)\big)+o(r),
 \qquad r\downarrow0.
 \end{aligned}
\]
It follows that
\[
 \frac{N_y(t+r)+N_y(t-r)-2N_y(t)}{r^2}
 =\frac{N'_+(t)-N'_-(t)+o(1)}r\longrightarrow+\infty.
\]

\smallskip
\noindent\textbf{Step III. Calculation at a fixed maximum.}
Suppose now that \(N'_+(t)=N'_-(t)\). Then \(N\), and therefore
\(M=N+\int_{z_*}^{\,\cdot}Y_M\), is differentiable at \(t\).
Fix any \(c\in\Max(t)\), and keep \(c\) fixed as the height varies.
The function
\[
 D_c(z)=M(z)-s(c,z)
\]
satisfies \(D_c(z)\ge0\), \(D_c(t)=0\), and is differentiable at
\(t\). Hence
\[
 D_c'(t)=0,
 \qquad D_c(t+\rho)=o(|\rho|)\quad(\rho\to0).
\]
For each sufficiently small \(\rho\), choose any
\(c_\rho\in\Max(t+\rho)\). The whole-plane estimate
\eqref{eq:mainLip} gives
\[
 \begin{aligned}
 |Y(c,t+\rho)-Y_M(t+\rho)|
 &=|Y(c,t+\rho)-Y(c_\rho,t+\rho)|\\
 &\le K|s(c,t+\rho)-s(c_\rho,t+\rho)|\\
 &=K D_c(t+\rho)=o(|\rho|).
 \end{aligned}
\]
In particular, for every \(\eta>0\) and all sufficiently small
\(|r|\),
\[
 \left|\int_t^{t+r}\big(Y(c,z)-Y_M(z)\big)\dd z\right|
 \le K\eta\int_0^{|r|}\rho\dd\rho
 =\frac{K\eta}{2}r^2.
\]
The integral is therefore \(o(r^2)\) for either sign of \(r\).

Since \(s_z(c,z)=P(c,z)+Y(c,z)\), the definitions of \(N_y\)
and \(D_c\) give, for signed \(r\),
\begin{equation}\label{eq:contact}
 \begin{aligned}
 N_y(t+r)-N_y(t)
 ={}&M(t+r)-M(t)\\
    &-\int_t^{t+r}\big(Y_M(z)+P(y,z)\big)\dd z\\
 ={}&D_c(t+r)
      +\int_t^{t+r}\big(P(c,z)-P(y,z)\big)\dd z\\
    &+\int_t^{t+r}\big(Y(c,z)-Y_M(z)\big)\dd z.
 \end{aligned}
\end{equation}
By Proposition~\ref{prop:key}, the difference
\[
 H_{c,y}(z)=P(c,z)-P(y,z)
\]
is analytic near \(t\). For \(r>0\), its two signed integrals satisfy
\[
 \begin{aligned}
 \int_t^{t+r}H_{c,y}(z)\dd z
 +\int_t^{t-r}H_{c,y}(z)\dd z
 &=\int_0^r H_{c,y}(t+\rho)\dd\rho
   -\int_0^r H_{c,y}(t-\rho)\dd\rho\\
 &=\int_0^r\big(H_{c,y}(t+\rho)-H_{c,y}(t-\rho)\big)\dd\rho\\
 &=\int_0^r\big(2\rho H'_{c,y}(t)+o(\rho)\big)\dd\rho\\
 &=r^2H'_{c,y}(t)+o(r^2).
 \end{aligned}
\]
Here the last remainder follows directly from differentiability:
for every \(\eta>0\), the absolute value of the integrated remainder
is at most \(\int_0^r2\eta\rho\dd\rho=\eta r^2\) when \(r\)
is sufficiently small. Adding \eqref{eq:contact} for \(r\) and
\(-r\) now gives
\[
 \begin{aligned}
 N_y(t+r)+N_y(t-r)-2N_y(t)
 ={}&D_c(t+r)+D_c(t-r)\\
    &+r^2H'_{c,y}(t)+o(r^2).
 \end{aligned}
\]
Both contact terms are nonnegative. Thus \eqref{eq:key} implies
\begin{equation}\label{eq:second}
 \begin{aligned}
 \liminf_{r\downarrow0}
 \frac{N_y(t+r)+N_y(t-r)-2N_y(t)}{r^2}
 &\ge H'_{c,y}(t)\\
 &=\left.\frac{d}{dz}\big[P(c,z)-P(y,z)\big]\right|_{z=t}\\
 &\ge|\Delta_hA(c,t)|-\eps(y,t)Q_z(y,t)\\
 &\ge m(t)-\gamma_y.
 \end{aligned}
\end{equation}
Only the pressure difference with both horizontal points fixed has
been differentiated.

\smallskip
\noindent\textbf{Step IV. Application of the convexity criterion and the distant limit.}
Define
\[
 F_y(z)=N_y(z)+\frac{\gamma_y-\kappa}{2}z^2.
\]
Its one-sided derivatives are finite and satisfy
\[
 (F_y)'_+(t)-(F_y)'_-(t)=N'_+(t)-N'_-(t)\ge0.
\]
At every \(t\in(a_1,a_2)\setminus(\mathcal E\cup Z_y)\), the
case of unequal one-sided derivatives or \eqref{eq:second} gives
\[
 \begin{aligned}
 \liminf_{r\downarrow0}
 \frac{F_y(t+r)+F_y(t-r)-2F_y(t)}{r^2}
 &\ge m(t)-\gamma_y+\gamma_y-\kappa\\
 &=m(t)-\kappa\ge0.
 \end{aligned}
\]
Corollary~\ref{lem:convex} applies, so \(F_y\) is convex on \(J_0\).

Choose a sequence of the admissible reference points with
\(|y_n|\to\infty\). Since \(Q=-p-|u|^2/2\),
\[
 \gamma_{y_n}
 \le\sup_{z\in J_0}
       \big(|p_z(y_n,z)|+|u(y_n,z)|\,|u_z(y_n,z)|\big)
 \longrightarrow0
\]
by Theorem~\ref{thm:Galdi}. Decay of \(P\) also gives
\[
 \|N_{y_n}-N\|_{L^\infty(J_0)}
 \le(a_2-a_1)\sup_{z\in J_0}|P(y_n,z)|\longrightarrow0.
\]
Consequently,
\[
 \left\|F_{y_n}-\left(N-\frac\kappa2z^2\right)\right\|_{L^\infty(J_0)}
 \le(a_2-a_1)\sup_{z\in J_0}|P(y_n,z)|
       +\frac{\gamma_{y_n}}2\max_{z\in J_0}z^2
 \longrightarrow0.
\]
For \(\alpha,\beta\in J_0\) and \(0\le\theta\le1\), pass to the
limit in
\[
 F_{y_n}\big((1-\theta)\alpha+\theta\beta\big)
 \le(1-\theta)F_{y_n}(\alpha)+\theta F_{y_n}(\beta).
\]
This proves that \(N(z)-\kappa z^2/2\) is convex on \(J_0\).
Taking \(\kappa=0\) on arbitrary compact subintervals proves that
\(N\) is convex on \(I\).

\smallskip
\noindent\textbf{Step V. Lower semicontinuity of \(m\) and strict convexity.}
Let \(t_n\to t\in I\). After passing to a subsequence realizing
\(\liminf_n m(t_n)\), choose minimizing points
\(c_n\in\Max(t_n)\). The maxima lie in a common compact disk, so a
further subsequence satisfies \(c_n\to c\in\Max(t)\). Continuity
of \(\Delta_hA\) gives
\[
 m(t)\le|\Delta_hA(c,t)|
       =\lim_{n\to\infty}|\Delta_hA(c_n,t_n)|
       =\liminf_{n\to\infty}m(t_n).
\]
Thus \(m\) is lower semicontinuous. If
\(t\in I\setminus\mathcal E\), the distant-point construction on
that single slice supplies a regular \(y\) with \(s(y,t)<M(t)\).
Proposition~\ref{prop:key} gives
\[
 |\Delta_hA(c,t)|>0\qquad\text{for every }c\in\Max(t).
\]
The minimum over the compact set \(\Max(t)\) is therefore positive:
\(m(t)>0\).

Every nonempty open subinterval \(U\subset I\) contains a point
\(t_0\notin\mathcal E\). Lower semicontinuity at this point gives
a closed interval \([\alpha,\beta]\subset U\), with
\(\alpha<\beta\), on which
\[
 m(t)\ge\kappa:=\frac12m(t_0)>0.
\]
The convexity already proved for \(N(z)-\kappa z^2/2\) yields,
for \(0<\theta<1\),
\[
 \begin{aligned}
 N\big((1-\theta)\alpha+\theta\beta\big)
 &\le(1-\theta)N(\alpha)+\theta N(\beta)\\
 &\quad-\frac\kappa2
   \left((1-\theta)\alpha^2+\theta\beta^2
                  -\big((1-\theta)\alpha+\theta\beta\big)^2\right)\\
 &=(1-\theta)N(\alpha)+\theta N(\beta)
       -\frac\kappa2\theta(1-\theta)(\beta-\alpha)^2.
 \end{aligned}
\]
Thus \(N\) cannot be affine on any nonempty open subinterval of
\(I\). For a convex function, equality at an interior point of a
chord forces affinity on the whole chord interval. Hence \(N\) is
strictly convex on \(I\).
\end{proof}

\appendix
\section{Signs of reduced real analytic denominators}\label{sec:appendix}

We prove the real analytic denominator lemma used in
Lemma~\ref{lem:sign}. Write \(\mathcal O_p\) for the ring of real
analytic germs at \(p\), and
\(\mathcal O_d=\R\{x_1,\dots,x_d\}\).
We use real Weierstrass preparation and division; their complex
versions are discussed in Herv\'e
\cite[Chapter II, Sections 1, 3--4]{Herve}.

\begin{lemma}\label{lem:denominator}
Let \(N,D\) be real analytic on \(\R^3\), with \(D\not\equiv0\).
There is a cover by connected open sets \(U_i\) and local
representations of \(N/D\) by \(N_i/D_i\) on \(U_i\) such that
\(N_i,D_i\) are relatively prime as germs at every point of \(U_i\).
On an overlap,
\begin{equation}\label{eq:units}
 D_i=u_{ij}D_j
\end{equation}
for a nowhere vanishing real analytic function \(u_{ij}\).
There are constants \(\sigma_i\in\{-1,1\}\) such that the signs
\(\sgn(\sigma_iD_i)\) agree wherever defined and nonzero. They give
a locally constant sign on the set where \(N/D\) has a real analytic
extension as a germ.
\end{lemma}

\begin{proof}
\textbf{Step I. Unique factorization of real analytic germs.}
Complexify a real analytic germ and apply Weierstrass preparation
or division. Conjugation gives another preparation or division of
the same real germ. Uniqueness therefore makes the resulting units,
polynomials, quotients and remainders real.

We prove that \(\mathcal O_d\) is a unique factorization domain by
induction on \(d\). For \(d=1\), every nonzero germ is
\(x_1^m u(x_1)\), with \(u(0)\ne0\).
For the induction step, let \(f\in\mathcal O_d\) be a nonzero
nonunit and let \(f_m\) be its first nonzero homogeneous term.
Choose a real vector \(e\) with \(f_m(e)\ne0\), and use its direction
as the last coordinate \(t\). With \(x'=(x_1,\dots,x_{d-1})\),
preparation gives
\[
 f(x',t)=u(x',t)P(x',t),\qquad
 P=t^\ell+a_{\ell-1}(x')t^{\ell-1}+\cdots+a_0(x'),
 \qquad a_j(0)=0,
\]
where \(u\) is a unit. By the induction hypothesis and Gauss's
lemma, \(A[t]\), with \(A=\R\{x'\}\), is a unique factorization
domain. Since \(P\) is monic, its irreducible polynomial factors
can all be chosen monic; no nonunit constant factor occurs.
Every positive degree monic factor \(Q\) satisfies
\[
 Q(0,t)\mid P(0,t)=t^\ell,\qquad
 Q(0,t)=t^{\deg_t Q},
\]
so it is a nonunit germ.

Conversely, if \(P=fg\) in \(\mathcal O_d\), then
\(f(0,t)g(0,t)=t^\ell\), so both factors are regular in \(t\).
Write their preparations as \(f=u_1F\) and \(g=u_2G\).
The product \(FG\) is monic and distinguished, and uniqueness of
preparation gives
\[
 P=FG,\qquad u_1u_2=1.
\]
If both \(f\) and \(g\) are nonunits, both \(F\) and \(G\) have
positive degree. Thus factorizations into nonunit germs correspond,
up to units, to monic polynomial factorizations. Existence and
uniqueness in \(A[t]\) give existence and uniqueness in
\(\mathcal O_d\).

\smallskip
\noindent\textbf{Step II. Relative primality on a neighborhood.}
If \(N\equiv0\), take the single representation \(0/1\); all the
conclusions hold with sign \(+1\). Otherwise, analytic uniqueness
on \(\R^3\) makes both \(N_p\) and \(D_p\) nonzero germs at every
point \(p\). Step~I permits the cancellation
\[
 N=g n,\qquad D=g d,\qquad \gcd(n,d)=1
 \quad\hbox{in }\mathcal O_p.
\]
Choose analytic representatives on a neighborhood of \(p\), where
these identities still hold. If \(n\) or \(d\) is a unit, shrink
the neighborhood so that this representative is nowhere zero.
The two germs are then relatively prime at every point there.

Suppose both reduced germs are nonunits. Translate \(p\) to the
origin. The product of their first nonzero homogeneous terms is
a nonzero real polynomial, so a real direction is regular for
both germs. In the corresponding coordinates, prepare
\[
 n=aP,\qquad d=bT,\qquad
 P(0,t)=t^r,\qquad T(0,t)=t^s,
 \qquad r,s\ge1,
\]
where \(a,b\) are units and \(P,T\in A[t]\) are monic, with
\(A=\R\{x'\}\). Put \(K=\operatorname{Frac}(A)\).
If \(P,T\) had a common factor of positive degree in \(K[t]\),
Gauss's lemma, together with their monicity, would give a monic
common factor \(Q\in A[t]\). Its specialization would satisfy
\(Q(0,t)=t^{\deg_t Q}\), making \(Q\) a common nonunit germ of
\(n,d\). Consequently,
\[
 \gcd_{K[t]}(P,T)=1,\qquad
 0\ne R(x'):=\Res_t(P,T)\in A.
\]
The resultant identity gives polynomials \(U,V\in A[t]\) with
\[
 R(x')=U(x',t)P(x',t)+V(x',t)T(x',t).
\]
Choose a product neighborhood \(B\times I\) on which these
identities hold, \(a,b\) are nowhere zero, and the base box \(B\)
is connected. Since \(R\) is not identically zero, analytic
uniqueness gives
\[
 R_{q'}\ne0\quad\hbox{as a germ at every }q'\in B,
\]
including points where \(R(q')=0\).

Suppose a nonunit germ \(H\in\mathcal O_q\), for
\(q=(q',t_q)\in B\times I\), divided both \(P\) and \(T\).
From \(P=HJ\) in \(\mathcal O_q\), restriction to \(x'=q'\)
gives
\[
 P(q',t_q+\tau)
 =H(q',t_q+\tau)J(q',t_q+\tau).
\]
The left side is a monic polynomial in \(\tau\), hence is not
the zero germ. Thus \(H(q',t_q+\tau)\) has a finite order
\(m\ge1\) at \(\tau=0\). Preparation at \(q\), with
\(y'=x'-q'\), gives
\[
 H=\eta W,\qquad
 W(y',\tau)=\tau^m+
 c_{m-1}(y')\tau^{m-1}+\cdots+c_0(y'),
 \qquad c_j(0)=0,
\]
where \(\eta\) is a unit. The resultant identity implies
\(W\mid R(q'+y')\) in \(\mathcal O_q\).
Such divisibility would give remainder zero in Weierstrass
division by \(W\). But the same division has quotient zero and
remainder \(R(q'+y')\), because this is independent of \(\tau\)
and
\[
 \deg_\tau R=0<m,\qquad R_{q'}\ne0.
\]
Uniqueness of division is a contradiction. Hence \(n,d\) are
relatively prime at every point of \(B\times I\). Applying this
construction at each center gives the connected cover and the
representations \(N_i/D_i\).

\smallskip
\noindent\textbf{Step III. Units on overlaps and the sign choice.}
Equality of the quotient germs gives, throughout \(U_i\cap U_j\),
\[
 N_iD_j=N_jD_i.
\]
At any point of the overlap, unique factorization and
\(\gcd(N_i,D_i)=1\) imply \(D_i\mid D_j\); interchanging \(i,j\)
gives \(D_j\mid D_i\). More explicitly, for every irreducible
factor \(\pi\) of \(D_i\), the multiplicity \(\nu_\pi\) satisfies
\[
 \nu_\pi(N_i)=0,\qquad
 \nu_\pi(D_j)=\nu_\pi(N_j)+\nu_\pi(D_i)
 \ge \nu_\pi(D_i).
\]
Write \(D_j=\alpha D_i\) and \(D_i=\beta D_j\) in the local
ring. Since \(D_i\ne0\), cancellation gives \(\alpha\beta=1\).
Thus \(\beta\) is a unit and
\[
 D_i=\beta D_j,\qquad N_i=\beta N_j.
\]
Represent these unit germs on small neighborhoods. Two such
representatives \(u,\widetilde u\) satisfy
\((u-\widetilde u)D_j=0\), and hence agree on the dense set
where \(D_j\ne0\), and therefore everywhere on their common
domain. They glue to the nowhere vanishing analytic function
\(u_{ij}\) in \eqref{eq:units}, including at zeros of \(D_j\).
Cancellation on double and triple overlaps gives
\[
 u_{ii}=1,\qquad
 u_{ji}=u_{ij}^{-1},\qquad
 u_{ij}u_{jk}=u_{ik}.
\]

Set \(\epsilon_{ij}=\sgn u_{ij}\). These locally constant
functions obey
\(\epsilon_{ij}\epsilon_{jk}=\epsilon_{ik}\).
Form
\[
 E=\left(\coprod_i U_i\times\{-1,1\}\right)\big/\sim,
 \qquad
 (x,\sigma)_i\sim
 (x,\sigma\epsilon_{ij}(x))_j .
\]
The cocycle identity defines a two-sheeted cover
\(E\longrightarrow\R^3\) on the whole ambient space, since the
\(\epsilon_{ij}\) are defined also on the denominator zero sets.
Simple connectivity of \(\R^3\) gives a continuous section:
fix a sheet over one point and lift paths; homotopy independence
makes their endpoints well defined. Its local labels are constant
on the connected \(U_i\), say \(\sigma_i\in\{-1,1\}\), and satisfy
\[
 \sigma_j=\sigma_i\epsilon_{ij},\qquad
 \sgn(\sigma_iD_i)
 =\sigma_i\epsilon_{ij}\sgn D_j
 =\sgn(\sigma_jD_j)
\]
where the denominators are nonzero.

Finally, let \(\mathcal A\) be the set where \(N/D\) has a real
analytic extension as a germ. If \(p\in\mathcal A\cap U_i\),
write that germ as \(f\in\mathcal O_p\). Then
\[
 N_i=fD_i,\qquad \gcd(N_i,D_i)=1,
\]
so \(D_i\) is a unit at \(p\). Conversely, a unit denominator
gives an analytic quotient. Therefore
\[
 \mathcal A\cap U_i=\{p\in U_i:D_i(p)\ne0\}.
\]
On this open set \(\sgn(\sigma_iD_i)\) is locally constant;
the overlap calculation makes these local signs agree.
\end{proof}

\medskip
\noindent\textbf{Acknowledgment.}
L. Zhang is partially supported by NSFC under grant 12484540, 12494541
and National Key RD program of China Grant No.2021YFA1000800. W. Wang was supported by NSFC under grant 12471219 and Natural Science
Foundation of Liaoning Province (No.2026-MS-001).

\smallskip
\noindent\textbf{Data availability.}
Data sharing is not applicable to this article as no datasets were
generated or analyzed during the current study.

\smallskip
\noindent\textbf{Conflict of interest.}
The authors declare that they have no conflict of interest.

\smallskip
\noindent
\textbf{Use of artificial intelligence.}
The authors used ChatGPT (OpenAI, GPT-6 pro) for language editing,
manuscript organization, and assistance in checking mathematical arguments.
ChatGPT (OpenAI, GPT-6.3 Astra) was also used to organize the presentation
of Step~IV, in particular the proof of Proposition~\ref{prop:key}.
The authors take responsibility for the final text, proofs, and references.


\begin{thebibliography}{99}
\bibitem{CPZZ}
B. Carrillo, X. Pan, Qi S. Zhang, N. Zhao. Decay and vanishing of some D-solutions of the Navier--Stokes equations. Arch. Ration. Mech. Anal. 237 (2020), no. 3, 1383--1419.

\bibitem{Chae2014}
D. Chae. Liouville-type theorems for the forced Euler equations and the Navier--Stokes equations. Commun. Math. Phys., 326 (2014) 37--48.

\bibitem{Chae2021}
D. Chae. Relative decay conditions on Liouville type theorem for the steady Navier--Stokes system. J. Math. Fluid Mech. 23 (2021), no. 1, Paper No. 21, 6 pp.

\bibitem{ChaeWolf}
D. Chae and J. Wolf,
\emph{On Liouville type theorems for the steady Navier--Stokes
equations in \(\R^3\)},
J. Differential Equations \textbf{261} (2016), 5541--5560.
\href{https://doi.org/10.1016/j.jde.2016.08.014}{doi:10.1016/j.jde.2016.08.014}.

\bibitem{Chae-Wolf2019}
D. Chae, J. Wolf. On Liouville type theorem for the stationary Navier--Stokes equations. Calc. Var. Partial Differential Equations 58 (2019), no. 3, Paper No. 111, 11 pp.

\bibitem{Galdi}
G. P. Galdi,
\emph{An Introduction to the Mathematical Theory of the
Navier--Stokes Equations: Steady-State Problems}, 2nd ed.,
Springer Monographs in Mathematics, Springer, New York, 2011.

\bibitem{GW1978}
{D. Gilbarg, H. F. Weinberger. Asymptotic properties of steady plane solutions of the Navier--Stokes equations with bounded Dirichlet integral. Ann. Scuola Norm. Sup. Pisa Cl. Sci. 5 (1978), no. 2, 381--404.}

\bibitem{Herve}
M. Herv\'e,
\emph{Several Complex Variables: Local Theory},
Tata Institute of Fundamental Research Studies in Mathematics,
vol.~1, Oxford University Press, Bombay, 1963.

\bibitem{KNSS}
G. Koch, N. Nadirashvili, G. A. Seregin and V. \v Sver\'ak,
\emph{Liouville theorems for the Navier--Stokes equations and
applications}, Acta Math. \textbf{203} (2009), 83--105.
\href{https://doi.org/10.1007/s11511-009-0039-6}{doi:10.1007/s11511-009-0039-6}.

\bibitem{KPR2015}
M. Korobkov, K. Pileckas and R. Russo,
\emph{The Liouville theorem for the steady-state Navier--Stokes
problem for axially symmetric 3D solutions in absence of swirl},
J. Math. Fluid Mech. \textbf{17} (2015), 287--293.
\href{https://doi.org/10.1007/s00021-015-0202-0}{doi:10.1007/s00021-015-0202-0}.

\bibitem{KPR2016}
M. Korobkov, K. Pileckas and R. Russo,
\emph{Addendum to: The Liouville theorem for the steady-state
Navier--Stokes problem for axially symmetric 3D solutions in absence
of swirl}, J. Math. Fluid Mech. \textbf{18} (2016), 207.
\href{https://doi.org/10.1007/s00021-015-0241-6}{doi:10.1007/s00021-015-0241-6}.

\bibitem{KTW}
H. Kozono, Y. Terasawa, Y. Wakasugi. Asymptotic behavior of solutions to elliptic and parabolic equations with unbounded coefficients of the second order in unbounded domains. Math. Ann. 380 (2021), no. 3--4, 1105--1117.

\bibitem{Leray}
J. Leray. \'{E}tude de diverses \'{e}quations int\'{e}grales non lin\'{e}aires et de quelques probl\`{e}mes que
pose l'hydrodynamique. J. Math. Pures Appl., 12 (1933), 1--82.

\bibitem{Morrey}
C. B. Morrey, Jr.,
\emph{On the analyticity of the solutions of analytic non-linear
elliptic systems of partial differential equations. Part I.
Analyticity in the interior},
Amer. J. Math. \textbf{80} (1958), 198--218.
\href{https://doi.org/10.2307/2372830}{doi:10.2307/2372830}.

\bibitem{Se}
G. Seregin, \emph{Liouville type theorem for stationary Navier--Stokes
equations}, Nonlinearity \textbf{29} (2016), 2191--2195.
\href{https://arxiv.org/abs/1512.02915}{arXiv:1512.02915}.

\bibitem{Se2}
G. Seregin. Remarks on Liouville type theorems for steady-state Navier--Stokes equations. Algebra \& Analysis, 30, no.2, pp. 238--248, (2018).

\bibitem{SeWang}
G. Seregin, W. Wang. Sufficient conditions on Liouville type theorems for the 3D steady Navier--Stokes equations. Algebra i Analiz 31 (2019), no. 2, 269--278. Reprinted in St. Petersburg Math. J. 31 (2020), no. 2, 387--393.

\bibitem{Tsai-2018}
T.-P. Tsai. Lectures on Navier--Stokes equations. Graduate Studies in Mathematics, 192. American Mathematical Society, Providence, RI, 2018.

\end{thebibliography}
\end{document}